\documentclass[final,1p,times]{elsarticle}
\usepackage{amssymb}
\usepackage{amsmath}
\usepackage{amsthm}
\usepackage[utf8]{inputenc}
\usepackage{marginnote}
\usepackage{amsfonts}
\usepackage{textcomp}
\usepackage{color,soul}
\usepackage{placeins}
\usepackage{tikz}
\usepackage{makecell}
\usepackage{mathrsfs}
\usepackage{amssymb}
\usepackage{graphicx}
\usepackage{hyperref}
\usepackage[none]{hyphenat}
\usepackage{lipsum}
\newtheorem{theorem}{Theorem}[section]
\newtheorem{proposition}[theorem]{Proposition}
\newtheorem{example}[theorem]{Example}
\newtheorem{lemma}[theorem]{Lemma}
\newtheorem{corollary}[theorem]{Corollary}

\theoremstyle{definition}
\newtheorem{definition}[theorem]{Definition}

\allowdisplaybreaks
\journal{}

\begin{document}

\begin{frontmatter}

\title{On the Structure and Stability of Carleson Frames}

\author[ucf]{Shankhadeep Mondal}
\ead{shankhadeep.mondal@ucf.edu}
\author[ucf]{R. N. Mohapatra}
\ead{ram.mohapatra@ucf.edu}

\address[ucf]{Department of Mathematics,
University of Central Florida,
Orlando, FL 32816, USA}

		\cortext[shan]{Corresponding Author: Shankhadeep Mondal (shankhadeep.mondal@ucf.edu, shankhadeep000@gmail.com)}

\begin{abstract}
We study when a frame in a separable infinite-dimensional Hilbert space admits a dual that is a Carleson frame generated by a diagonal operator. Using Hardy-space interpolation, we characterize the existence of such duals through the analysis operator of the original frame and a complete orthogonal system of evaluation vectors. We show that infinite excess is necessary but not sufficient for their existence. For a fixed generating diagonal operator or, equivalently, a fixed admissible interpolating zero set—the Carleson dual is unique. Its synthesis kernel is a Blaschke invariant subspace, which provides a link between dual-frame geometry and Hardy-space structure. We further describe the topology of the set of Carleson duals using projections onto these kernels, establish stability results for interpolating zero sets under operator-norm convergence, and give conditions for completeness and total disconnectedness.
\end{abstract}


\end{frontmatter}

\section{Introduction}

Frames provide stable and redundant representations
of vectors in Hilbert spaces and have important
applications in harmonic analysis, operator theory,
sampling theory, and signal processing
\cite{Christensen2016,Young1980}. Among various
structured frames, operator-generated frames of
the form $\{T^kg\}_{k=0}^{\infty}$ have attracted
considerable attention, particularly in connection
with dynamical sampling
\cite{AldroubiCabrelliKrishtalMolter2026}.

The structure of frames generated by iterates
of normal operators has been extensively
investigated by Aldroubi et al.~\cite{Aldroubi2017}.
Further developments concerning operator-orbit
representations and their frame properties
were obtained by Christensen et.al.~\cite{Christensen2019}.
The present work builds on these results
but focuses on a different question:
whether a prescribed frame admits a dual
whose generating operator is diagonal
with Carleson interpolating eigenvalues.

An important class of operator-generated frames
is formed by Carleson frames, which arise from
diagonal operators whose eigenvalues constitute
Carleson interpolating sequences in the unit disk.
Their construction relies on the classical theory
of analytic interpolation, Hardy spaces, and
Blaschke products
\cite{Carleson1958,Duren1970,Garnett2007,
Nikolski2002,Beurling1949}.
Carleson frames possess several notable structural properties, including infinite excess and linear independence of every finite subfamily. Their behavior under finite erasures is also closely related to the spectral properties of the generating diagonal operator
\cite{ChristensenHasannasabPhilippStoeva2024,
KrishtalMiller2026}.

Although the structure and redundancy of Carleson
frames have been investigated, their role as dual
frames of a prescribed frame raises additional
questions. In particular, requiring a dual frame
to possess a Carleson orbit representation imposes
strong restrictions on its synthesis operator,
interpolating sequence, and reconstruction
structure. This motivates the study of
\emph{Carleson dual frames}, namely, Carleson
frames that are duals of a given frame.

The main motivation of this paper is to understand
the existence, uniqueness, geometry, and topology
of Carleson dual frames. More precisely, we address
the following questions:

\begin{itemize}

\item \textbf{Existence and characterization.}
Given a frame $F$, under what conditions does
$F$ admit a Carleson dual? Can such duals be
characterized through Hardy-space interpolation
and the analysis operator of $F$?

\item \textbf{Redundancy and excess.}
What restrictions does the existence of a
Carleson dual impose on the excess of $F$?
In particular, is infinite excess sufficient
for the existence of a Carleson dual?

\item \textbf{Uniqueness and extremal structure.}
To what extent is a Carleson dual determined
by its generating diagonal operator or
interpolating zero set? What can be said
about the extremal properties of the
corresponding family of dual frames?

\item \textbf{Topology and completeness.}
What are the topological properties of the
set $\mathcal D_{\mathrm C}(F)$ of all
Carleson duals of $F$? Under what conditions
is this set closed or complete in the
synthesis-operator norm?

\item \textbf{Connectedness and Blaschke products.}
Can $\mathcal D_{\mathrm C}(F)$ contain
nonconstant continuous paths, or is it
totally disconnected? How is its topology
related to the interpolating zero sets
of the associated Blaschke products?

\end{itemize}

We investigate these questions using the
operator-theoretic description of dual frames
and the interpolation structure of Carleson
frames. Our results establish necessary
conditions for existence, characterize
Carleson duals through weighted evaluation
operators, and describe their synthesis
kernels in terms of Blaschke invariant
subspaces. We also investigate the relationship between Carleson frames and frames generated by unitary group representations, identifying structural restrictions on their orbit representations and characterizing the existence of Carleson duals through orthogonal evaluation systems. We also obtain uniqueness and
stability results and develop a framework
for studying the topology of
$\mathcal D_{\mathrm C}(F)$.

The paper is organized as follows. Section 2 recalls
the necessary background on frames, Hardy spaces,
and Carleson interpolation. In Section 3, we
establish existence criteria for Carleson dual
frames and investigate their relationships with
infinite excess, orthogonal evaluation systems,
and unitary group representations. Section 4
examines extremal properties of Carleson frames
and their duals, while Section 5 studies
uniqueness and rigidity through the associated
synthesis kernels and Blaschke products.
Section 6 develops the topological and stability
properties of Carleson dual frames. Finally,
Section 7 presents concluding remarks and
directions for further investigation.

\section{Preliminaries and Structural Properties of Carleson Frames}

Throughout this paper, $\mathcal H$ denotes a separable
infinite-dimensional complex Hilbert space, with inner
product linear in the first variable. We write
$\mathbb N_0=\{0,1,2,\ldots\}$ and denote by
$\mathcal B(\mathcal H,\mathcal K)$ the space of bounded
linear operators from $\mathcal H$ into $\mathcal K$. 
In this section, we recall the basic notions
of frame theory, Hardy spaces, and Carleson
interpolation that will be used throughout
the paper. We also discuss some fundamental
structural properties of Carleson frames,
including their synthesis operators,
redundancy, and linear independence.
These observations provide the framework
for investigating the existence and
properties of Carleson dual frames in
the subsequent sections.

We first recall the basic notions of frame theory
\cite{Christensen2016}. A sequence
$F=\{f_k\}_{k\geq0}\subset\mathcal H$ is called a
\emph{frame} if there exist constants $A,B>0$ such that
\[
A\|x\|^2\leq
\sum_{k=0}^{\infty}|\langle x,f_k\rangle|^2
\leq B\|x\|^2,\qquad x\in\mathcal H.
\]
If only the upper inequality holds, $F$ is called a
\emph{Bessel sequence}. The analysis and synthesis
operators of a Bessel sequence $F$ are given by
\[
U_Fx=(\langle x,f_k\rangle)_{k\geq0},
\qquad
T_F(c_k)_{k\geq0}=\sum_{k=0}^{\infty}c_kf_k.
\]
The frame operator $S_F=T_FU_F$ is positive and
invertible whenever $F$ is a frame.

A Bessel sequence $G=\{g_k\}_{k\geq0}$ is called
a \emph{dual frame} of $F$ if $T_GU_F=I_{\mathcal H}$,
or equivalently,
\[
x=\sum_{k=0}^{\infty}\langle x,f_k\rangle g_k,
\qquad x\in\mathcal H.
\]
The canonical dual is $\{S_F^{-1}f_k\}_{k\geq0}$.
The \emph{excess} of $F$ is defined by
$\operatorname{exc}(F)=\dim\ker T_F$. Since $U_F$
has closed range,
\[
\operatorname{exc}(F)
=\operatorname{codim}\operatorname{ran}U_F.
\]

\subsection{Hardy spaces and Carleson interpolation}

Let $\mathbb D=\{z\in\mathbb C:|z|<1\}$.
The Hardy space $H^2(\mathbb D)$ consists of all
analytic functions $h(z)=\sum_{k=0}^{\infty}c_kz^k$
satisfying $\sum_{k=0}^{\infty}|c_k|^2<\infty$.
We identify $H^2(\mathbb D)$ with
$\ell^2(\mathbb N_0)$ through their coefficients.
The reproducing kernel at $w\in\mathbb D$ is
\[
k_w(z)=\frac{1}{1-\overline wz},
\qquad
h(w)=\langle h,k_w\rangle_{H^2}.
\]
In particular,
$\|k_w\|=(1-|w|^2)^{-1/2}$.

A sequence $Z=\{z_j\}_{j\geq0}$ of distinct points
in $\mathbb D$ is called a \emph{Carleson
interpolating sequence} if
\[
\delta(Z):=
\inf_{j\geq0}\prod_{k\neq j}
\left|\frac{z_j-z_k}
{1-\overline{z_k}z_j}\right|>0.
\]
By Carleson's interpolation theorem
\cite{Carleson1958}, this condition is equivalent
to the normalized reproducing kernels
$\{\sqrt{1-|z_j|^2}\,k_{z_j}\}_{j\geq0}$
forming a Riesz sequence in $H^2(\mathbb D)$.

For such a sequence, the weighted evaluation
operator $E_Z:H^2(\mathbb D)\to\ell^2(\mathbb N_0)$,
defined by
\[
E_Zh=
\bigg(\sqrt{1-|z_j|^2}\,h(z_j)\bigg)_{j\geq0},
\]
is bounded and surjective.

We next recall the Blaschke products associated
with interpolating sequences; see
\cite{Duren1970,Garnett2007,Nikolski2002}.

\begin{definition}\label{def:blaschke-product}
Let $Z=\{z_j\}_{j\geq0}\subset\mathbb D$ satisfy
the Blaschke condition
$\sum_{j=0}^{\infty}(1-|z_j|)<\infty$.
The \emph{Blaschke product} associated with $Z$
is the analytic function
\[
B_Z(z)=\prod_{j=0}^{\infty}b_{z_j}(z),
\]
where
\[
b_a(z)=
\begin{cases}
\displaystyle
\frac{|a|}{a}\frac{a-z}{1-\overline az},
& a\neq0,\\[6pt]
z,&a=0.
\end{cases}
\]
\end{definition}

Every Carleson interpolating sequence satisfies
the Blaschke condition. Its associated Blaschke
product is an inner function whose zeros are
precisely the points of $Z$.

The following standard fact identifies the kernel
of the evaluation operator with a shift-invariant
subspace of the Hardy space.

\begin{proposition}\label{prop:blaschke-kernel}
Let $Z=\{z_j\}_{j\geq0}$ be a Carleson
interpolating sequence, and let $B_Z$ be its
associated Blaschke product. Then
\[
\ker E_Z=B_ZH^2(\mathbb D).
\]
Moreover, $B_ZH^2(\mathbb D)$ is a closed
infinite-dimensional subspace of $H^2(\mathbb D)$.
\end{proposition}

\begin{proof}
For $h\in H^2(\mathbb D)$, the equality $E_Zh=0$
holds precisely when $h(z_j)=0$ for every $j$.
By the canonical factorization theorem for
Hardy-space functions, this is equivalent to
$h=B_Zq$ for some $q\in H^2(\mathbb D)$.
Thus $\ker E_Z=B_ZH^2(\mathbb D)$.
Since multiplication by an inner function is
an isometry on $H^2(\mathbb D)$, this subspace
is closed and infinite-dimensional.
\end{proof}

We shall also use the model space
$K_B=H^2(\mathbb D)\ominus BH^2(\mathbb D)$
associated with an inner function $B$.
By Beurling's theorem \cite{Beurling1949},
the nonzero closed shift-invariant subspaces
of $H^2(\mathbb D)$ are precisely those of
the form $BH^2(\mathbb D)$.

\subsection{Carleson frames and duality}

We now recall the characterization of Carleson
frames generated by diagonal operators
\cite{ChristensenHasannasabPhilippStoeva2024,
KrishtalMiller2026}.

\begin{definition}\label{def:carleson-frame}
A frame $G=\{g_k\}_{k\geq0}$ for $\mathcal H$
is called a \emph{Carleson frame} if
$g_k=D^kg$ for some diagonal operator
$D\in\mathcal B(\mathcal H)$ and $g\in\mathcal H$,
where
\[
De_j=z_je_j,\qquad
g=\sum_{j=0}^{\infty}a_je_j,
\]
$\{e_j\}_{j\geq0}$ is an orthonormal basis,
$Z=\{z_j\}_{j\geq0}$ is a Carleson interpolating
sequence, and
\[
0<c\leq
\frac{|a_j|}{\sqrt{1-|z_j|^2}}
\leq C<\infty
\]
for some constants $c,C>0$.
\end{definition}

The following preliminary results recall
the synthesis-operator representation,
the frame characterization, and the
finite-erasure properties of Carleson
frames. These facts follow from the
established theory of diagonal operator
orbits; see~\cite{Aldroubi2017}
and the related results in~\cite{ChristensenHasannasabPhilippStoeva2024, KrishtalMiller2026}.
We include them for completeness and
to fix the notation used in the study
of Carleson duals.

\begin{proposition}\label{prop:carleson-synthesis}
Let $G=\{D^kg\}_{k\geq0}$ be a Carleson frame,
with the notation of
Definition~\ref{def:carleson-frame}.
Then, under the identification
$\ell^2(\mathbb N_0)\cong H^2(\mathbb D)$,
\[
T_Gh=\sum_{j=0}^{\infty}a_jh(z_j)e_j,
\qquad h\in H^2(\mathbb D).
\]
Consequently, $\ker T_G=B_ZH^2(\mathbb D),
\quad
\operatorname{exc}(G)=\infty.$
\end{proposition}

\begin{proof}
For a polynomial $h(z)=\sum_{k=0}^{N}c_kz^k$,
we have
\[
T_Gh=\sum_{k=0}^{N}c_kD^kg
=\sum_{j=0}^{\infty}a_jh(z_j)e_j.
\]
The coefficient bounds and the boundedness of
$E_Z$ show that the right-hand side defines
a bounded operator on $H^2(\mathbb D)$.
Since polynomials are dense in $H^2(\mathbb D)$,
the identity extends to every $h\in H^2(\mathbb D)$.

As $a_j\neq0$ for every $j$, we have
$T_Gh=0$ if and only if $h(z_j)=0$ for all $j$.
Proposition~\ref{prop:blaschke-kernel} now gives
$\ker T_G=B_ZH^2(\mathbb D)$, which is
infinite-dimensional.
\end{proof}

The following characterization
connects Carleson frames with
interpolating sequences.

\begin{proposition}
Let $D$ be diagonal with respect
to an orthonormal basis
$\{e_j\}_{j\geq 0}$, with
$De_j=z_je_j$ and $z_j\in\mathbb D$.
Let $g=\sum_{j=0}^{\infty}a_je_j$.
Then $G=\{D^kg\}_{k\geq 0}$
is a frame for $\mathcal H$ if
and only if $Z=\{z_j\}_{j\geq 0}$
is a Carleson interpolating sequence
and there exist constants $c,C>0$
such that
\[
c\sqrt{1-|z_j|^2}
\leq |a_j|
\leq C\sqrt{1-|z_j|^2},
\qquad j\geq 0.
\]
\end{proposition}

\begin{proof}
For $x=\sum_{j=0}^{\infty}x_je_j$,
we have
\[
\langle x,D^kg\rangle
=
\sum_{j=0}^{\infty}
x_j\overline{a_j}\,
\overline{z_j}^{\,k}.
\]
Hence the analysis operator of
$G$ is determined by the weighted
normalized reproducing kernels
associated with $Z$.
The frame inequalities for $G$
are equivalent to the Riesz
sequence inequalities for these
weighted kernels. By the
Hardy-space characterization of
Carleson interpolating sequences,
these inequalities hold precisely
when $Z$ is interpolating and
$|a_j|\asymp\sqrt{1-|z_j|^2}$.
\end{proof}

Although Carleson frames have infinite excess,
they possess no nontrivial finite linear
dependence. This follows directly from the
analytic structure of their synthesis operators. The following result establishes finite linear
independence of Carleson frames and characterizes
their stability under finite erasures in terms
of the eigenvalues of the generating operator.

\begin{proposition}\label{prop:carleson-independence}
Let $G=\{D^kg\}_{k\geq0}$ be a Carleson
frame with $De_j=z_je_j$, where
$Z=\{z_j\}_{j\geq0}$ is a Carleson
interpolating sequence. Then every finite
subset of $G$ is linearly independent.
Moreover, $G$ remains a frame after
deleting any finite collection of its
elements if and only if $0\notin Z$.
\end{proposition}

\begin{proof}
Suppose that
$\sum_{k=0}^{N}c_kD^kg=0$.
By Proposition~\ref{prop:carleson-synthesis},
the polynomial
$p(z)=\sum_{k=0}^{N}c_kz^k$
vanishes at every point of $Z$.
Since $Z$ contains infinitely many
distinct points, $p$ is identically
zero. Hence $c_k=0$ for all $k$,
proving finite linear independence.

Now suppose that $0\notin Z$.
Since $Z$ is a Carleson interpolating
sequence, it has no accumulation
point in $\mathbb D$. Consequently,
$\inf_{j\geq0}|z_j|>0$, and hence
$D$ is boundedly invertible.

Let $\Lambda\subset\mathbb N_0$ be
finite, and choose $N\in\mathbb N$
such that $\Lambda\subset
\{0,1,\ldots,N-1\}$. Since
$G=\{D^kg\}_{k\geq0}$ is a frame,
there exist constants $A,B>0$
such that
\[
A\|x\|^2\leq
\sum_{k=0}^{\infty}
|\langle x,D^kg\rangle|^2
\leq B\|x\|^2,
\qquad x\in\mathcal H.
\]
For every $x\in\mathcal H$, we have
\[
\begin{aligned}
\sum_{k=N}^{\infty}
|\langle x,D^kg\rangle|^2
&=
\sum_{k=0}^{\infty}
|\langle D^{*N}x,D^kg\rangle|^2\\
&\geq A\|D^{*N}x\|^2\\
&\geq
\frac{A}{\|D^{-N}\|^2}\|x\|^2.
\end{aligned}
\]
Thus $\{D^kg\}_{k\geq N}$ is a
frame for $\mathcal H$. Since
$\{D^kg\}_{k\notin\Lambda}$
contains this tail, it also
satisfies a positive lower frame
bound. Its upper frame bound
follows from that of $G$.
Therefore, deleting any finite
collection preserves the frame
property.

Conversely, suppose that $0\in Z$.
Then $De_{j_0}=0$ for some $j_0$.
Consequently,
\[
\langle D^kg,e_{j_0}\rangle=0,
\qquad k\geq1.
\]
Hence $\{D^kg\}_{k\geq1}$ is not
complete in $\mathcal H$ and
therefore cannot be a frame.
Thus the frame property is not
preserved under every finite
erasure.
\end{proof}

We now introduce the class of dual frames
studied in this paper.

\begin{definition}\label{def:carleson-dual}
Let $F=\{f_k\}_{k\geq0}$ be a frame for
$\mathcal H$. A Carleson frame
$G=\{D^kg\}_{k\geq0}$ is called a
\emph{Carleson dual frame} of $F$ if
$T_GU_F=I_{\mathcal H}$.

We denote the collection of all Carleson
dual frames of $F$ by
$\mathcal D_{\mathrm C}(F)$ and equip it
with the metric
\[
d(G,H)=\|T_G-T_H\|.
\]
\end{definition}

For a fixed frame $F$, we write
$M_F=\operatorname{ran}U_F\subset H^2(\mathbb D)$
and define
\[
\Phi_x(z)=(U_Fx)(z)
=\sum_{k=0}^{\infty}
\langle x,f_k\rangle z^k,
\qquad x\in\mathcal H.
\]
These analytic functions will be used to
characterize the existence of Carleson duals
in the following section. Finally, recall that the collection of all
dual synthesis operators of $F$ is
\[
\mathfrak D(F)=
\{T\in\mathcal B(H^2(\mathbb D),\mathcal H):
TU_F=I_{\mathcal H}\}.
\]
It is a closed affine subspace of
$\mathcal B(H^2(\mathbb D),\mathcal H)$.
Indeed, if $T_0U_F=I_{\mathcal H}$, then
\[
\mathfrak D(F)=
T_0+\{L\in\mathcal B(H^2(\mathbb D),\mathcal H):
LU_F=0\}.
\]
In particular, $\mathfrak D(F)$ is convex
and complete in the operator norm. The
corresponding properties of the subset
$\mathcal D_{\mathrm C}(F)$ are more
delicate because of the additional
Carleson interpolation constraints.

\begin{example}
Let $\mathcal H=\ell^2(\mathbb N)$ with its standard
orthonormal basis $\{e_j\}_{j=1}^{\infty}$.
Consider the sequence
\[
z_j=1-2^{-j}, \qquad j\geq 1,
\]
and define the diagonal operator $D$ and the vector
$g\in\mathcal H$ by
\[
De_j=z_je_j,
\qquad
g=\sum_{j=1}^{\infty}\sqrt{1-z_j^2}\,e_j.
\]
Since $Z=\{z_j\}_{j=1}^{\infty}$ is a Carleson
interpolating sequence and $\frac{|\langle g,e_j\rangle|}
{\sqrt{1-|z_j|^2}}=1,
\qquad j\geq 1,$
the sequence $G=\{D^kg\}_{k=0}^{\infty}$ is a
Carleson frame for $\mathcal H$. Moreover, its synthesis operator is given by
\[
T_Gh
=
\sum_{j=1}^{\infty}
\sqrt{1-z_j^2}\,h(z_j)e_j,
\qquad h\in H^2(\mathbb D).
\]
If $B_Z$ denotes the Blaschke product associated
with $Z$, then
\[
\ker T_G=B_ZH^2(\mathbb D).
\]
Consequently, $G$ has infinite excess, although
every finite subfamily of $G$ is linearly independent.
\end{example}

\begin{example}
Let $G=\{D^kg\}_{k=0}^{\infty}$ be the Carleson
frame constructed in the preceding example, and
let $S_G$ denote its frame operator. Define
\[
f_k=S_G^{-1}D^kg,\qquad k\geq 0,
\]
and set $F=\{f_k\}_{k=0}^{\infty}$. Then $F$
is a frame for $\mathcal H$, and
\[
T_GU_F
=
T_GU_GS_G^{-1}
=
S_GS_G^{-1}
=
I_{\mathcal H}.
\]
Thus $G$ is a Carleson dual frame of $F$.
Moreover, since $S_F=S_G^{-1}$, the frame
$G$ is the canonical dual of $F$.

Now let $A\in\mathcal B(\mathcal H)$ be a
bounded invertible operator, and define
\[
\widetilde F=\{Af_k\}_{k=0}^{\infty},
\qquad
\widetilde G=\{(A^{-1})^*D^kg\}_{k=0}^{\infty}.
\]
Then $\widetilde F$ and $\widetilde G$ are
dual frames, since
\[
T_{\widetilde G}U_{\widetilde F}
=
(A^{-1})^*T_GU_FA^*
=
I_{\mathcal H}.
\]
Furthermore, the frame operator of
$\widetilde F$ satisfies
\[
S_{\widetilde F}=AS_FA^*,
\]
and consequently,
\[
S_{\widetilde F}^{-1}Af_k
=
(A^{-1})^*S_F^{-1}f_k
=
(A^{-1})^*D^kg.
\]
Hence $\widetilde G$ is the canonical dual
of $\widetilde F$.

In particular, if $A$ is diagonal with
respect to the orthonormal basis
$\{e_j\}$ associated with $D$, then
$A$ commutes with $D$, and
\[
(A^{-1})^*D^kg
=
D^k(A^{-1})^*g.
\]
Since $A$ is bounded and invertible,
the coefficients of $(A^{-1})^*g$
satisfy the Carleson-frame coefficient
bounds. Therefore, $\widetilde G$
is again a Carleson frame and hence
a Carleson dual of $\widetilde F$.
\end{example}

\section{Existence and Characterization of Carleson Dual Frames}
We now ask when a given frame admits a dual that is also a Carleson frame.
Unlike an arbitrary dual, a Carleson dual must be generated by the orbit of
a diagonal operator whose eigenvalues form an interpolating sequence in the
unit disk. This requirement links the reconstruction identity for dual frames
to point evaluations in the Hardy space $H^2(\mathbb D)$. We use this
connection to obtain equivalent criteria for existence, first in terms of
the analysis coefficients of the given frame and then in terms of its
associated evaluation vectors. We also identify a necessary condition
involving the excess of the original frame.
\subsection{Interpolation Characterizations}
We first characterize the existence of a Carleson dual
in terms of interpolation conditions associated with
the original frame. Let $F=\{f_k\}_{k=0}^{\infty}$ be a frame for a
separable infinite-dimensional complex Hilbert space
$\mathcal H$. For each $x\in\mathcal H$, define
\[
\Phi_x(z)=\sum_{k=0}^{\infty}
\langle x,f_k\rangle z^k,
\qquad z\in\mathbb D.
\]

\begin{theorem}\label{thm:carleson-dual-characterization}

A frame $F=\{f_k\}_{k=0}^{\infty}$ admits a dual Carleson frame if and only if
there exist an orthonormal basis
$\{e_j\}_{j=0}^{\infty}$ of $\mathcal H$,
a Carleson interpolating sequence
$\{z_j\}_{j=0}^{\infty}\subset\mathbb D$,
and nonzero scalars $\{a_j\}_{j=0}^{\infty}$
such that
\[
0<c\leq
\frac{|a_j|}{\sqrt{1-|z_j|^2}}
\leq C<\infty
\]
for every $j\geq0$, and
\[
\Phi_x(z_j)=\frac{\langle x,e_j\rangle}{a_j},
\qquad x\in\mathcal H,\quad j\geq0.
\]
\end{theorem}

\begin{proof}
Suppose that $F$ admits a dual Carleson frame
$G=\{D^kg\}_{k=0}^{\infty}$, where $D$ is diagonal
with respect to an orthonormal basis
$\{e_j\}_{j=0}^{\infty}$. Write $De_j=z_je_j,\qquad
g=\sum_{j=0}^{\infty}a_je_j.$
By the characterization of Carleson frames,
$\{z_j\}_{j=0}^{\infty}$ is a Carleson
interpolating sequence and
\[
0<c\leq
\frac{|a_j|}{\sqrt{1-|z_j|^2}}
\leq C<\infty.
\]
Since $G$ is a dual frame of $F$, we have $x=\sum_{k=0}^{\infty}
\langle x,f_k\rangle D^kg,
\quad x\in\mathcal H.$
Taking the inner product with $e_j$ gives
\[
\begin{aligned}
\langle x,e_j\rangle
=\sum_{k=0}^{\infty}
\langle x,f_k\rangle
\langle D^kg,e_j\rangle
=a_j\sum_{k=0}^{\infty}
\langle x,f_k\rangle z_j^k
=a_j\Phi_x(z_j).
\end{aligned}
\]
Thus the required interpolation identity holds.

Conversely, suppose that the stated conditions
are satisfied. Define the diagonal operator
$D$ and the vector $g$ by
\[
De_j=z_je_j,\qquad
g=\sum_{j=0}^{\infty}a_je_j.
\]
The Carleson interpolation condition and the
bounds on $\{a_j\}$ imply that
$G=\{D^kg\}_{k=0}^{\infty}$ is a frame
for $\mathcal H$. For any $x\in\mathcal H$, let
\[
y=\sum_{k=0}^{\infty}
\langle x,f_k\rangle D^kg.
\]
The series converges in norm because both
$F$ and $G$ are Bessel sequences. Moreover,
for every $j\geq0$,
\[
\begin{aligned}
\langle y,e_j\rangle
=\sum_{k=0}^{\infty}
\langle x,f_k\rangle
\langle D^kg,e_j\rangle
=a_j\Phi_x(z_j)
=\langle x,e_j\rangle.
\end{aligned}
\]
Since $\{e_j\}_{j=0}^{\infty}$ is an
orthonormal basis, we obtain $y=x$.
Consequently, $x=\sum_{k=0}^{\infty}
\langle x,f_k\rangle D^kg,
\quad x\in\mathcal H,$
which proves that $G$ is a dual Carleson
frame of $F$.
\end{proof}

\begin{lemma}\label{lem:weighted-evaluation}
Let $Z=\{z_j\}_{j\geq 0}\subset\mathbb D$ be a Carleson
interpolating sequence, and let $\{a_j\}_{j\geq 0}$ satisfy
\[
0<c\leq \frac{|a_j|}{\sqrt{1-|z_j|^2}}\leq C<\infty.
\]
Define
\[
A_{Z,a}h=\bigl(a_jh(z_j)\bigr)_{j\geq 0},
\qquad h\in H^2(\mathbb D).
\]
Then $A_{Z,a}:H^2(\mathbb D)\to\ell^2(\mathbb N_0)$ is bounded
and surjective. If $B$ is the Blaschke product associated with
$Z$, then
\[
\ker A_{Z,a}=BH^2(\mathbb D).
\]
Moreover, if $F$ is a frame, $M_F=\operatorname{ran}U_F$, and
$A_{Z,a}U_F$ is bijective, then
$A_{Z,a}|_{M_F}:M_F\to\ell^2(\mathbb N_0)$ is bijective.
\end{lemma}

\begin{proof}
Let $E_Zh=(\sqrt{1-|z_j|^2}\,h(z_j))_{j\geq 0}$ be the
normalized evaluation operator. Carleson interpolation implies
that $E_Z$ is bounded and surjective. Writing
\[
A_{Z,a}=D_aE_Z,
\qquad
D_a(c_j)_{j\geq 0}
 =\left(\frac{a_j}{\sqrt{1-|z_j|^2}}c_j\right)_{j\geq 0},
\]
we see from the assumed bounds that $D_a$ is bounded and
invertible. Hence $A_{Z,a}$ is bounded and surjective. Since
$D_a$ is injective,
\[
\ker A_{Z,a}=\ker E_Z=BH^2(\mathbb D).
\]

Finally, the analysis operator $U_F$ maps the Hilbert space of
$F$ bijectively onto $M_F$. Thus
$A_{Z,a}U_F=(A_{Z,a}|_{M_F})U_F$. If the left-hand side is
bijective, so is $A_{Z,a}|_{M_F}$.
\end{proof}

We obtain several equivalent criteria for the existence of a dual Carleson frame in terms of
interpolation, analysis operators, and Hardy-space decompositions.
\begin{proposition}\label{prop:equivalent-carleson-dual}
Let $F=\{f_k\}_{k=0}^{\infty}$ be a frame for a
separable infinite-dimensional complex Hilbert space
$\mathcal H$. Identify $\ell^2(\mathbb N_0)$ with
the Hardy space $H^2(\mathbb D)$, and let
$U_F:\mathcal H\to H^2(\mathbb D)$ be the analysis
operator of $F$. Set $M_F=\operatorname{ran}U_F$.
Then the following statements are equivalent.
\begin{enumerate}
\item[(i)] $F$ admits a dual Carleson frame.

\item[(ii)] There exist an orthonormal basis
$\{e_j\}_{j=0}^{\infty}$ of $\mathcal H$,
a Carleson interpolating sequence
$Z=\{z_j\}_{j=0}^{\infty}\subset\mathbb D$,
and nonzero scalars $\{a_j\}_{j=0}^{\infty}$
satisfying
\[
0<c\leq
\frac{|a_j|}{\sqrt{1-|z_j|^2}}
\leq C<\infty,
\]
such that $\sum_{k=0}^{\infty}
z_j^k\langle x,f_k\rangle
=\frac{\langle x,e_j\rangle}{a_j}$
for every $x\in\mathcal H$ and $j\geq0$.

\item[(iii)] There exist a Carleson interpolating
sequence $Z=\{z_j\}_{j=0}^{\infty}$ and nonzero
scalars $\{a_j\}_{j=0}^{\infty}$ satisfying
$|a_j|\asymp\sqrt{1-|z_j|^2}$ such that
$A_{Z,a}U_F:\mathcal H\to\ell^2(\mathbb N_0)$
is unitary, where
\[
A_{Z,a}h=(a_jh(z_j))_{j=0}^{\infty},
\qquad h\in H^2(\mathbb D).
\]

\item[(iv)] There exist an orthonormal basis
$\{e_j\}_{j=0}^{\infty}$ of $\mathcal H$,
a Carleson interpolating sequence
$Z=\{z_j\}_{j=0}^{\infty}$, and nonzero scalars
$\{a_j\}_{j=0}^{\infty}$ satisfying
$|a_j|\asymp\sqrt{1-|z_j|^2}$ such that
\[
\sum_{k=0}^{\infty}
z_j^k\langle e_i,f_k\rangle
=\frac{\delta_{ij}}{a_j},
\qquad i,j\geq0.
\]

\item[(v)] There exist a Carleson interpolating
sequence $Z=\{z_j\}_{j=0}^{\infty}$ and nonzero
scalars $\{a_j\}_{j=0}^{\infty}$ satisfying
$|a_j|\asymp\sqrt{1-|z_j|^2}$ such that
\[
H^2(\mathbb D)=M_F\oplus BH^2(\mathbb D),
\]
where $B$ is the Blaschke product associated
with $Z$, and the restriction
\[
A_{Z,a}|_{M_F}:
(M_F,\|U_F^{-1}(\cdot)\|_{\mathcal H})
\longrightarrow\ell^2(\mathbb N_0)
\]
is unitary.
\end{enumerate}
\end{proposition}

\begin{proof}
We prove the equivalences successively.

$(i)\Rightarrow(ii)$.
Suppose that $F$ admits a dual Carleson frame
$G=\{D^kg\}_{k=0}^{\infty}$, where $D$ is
diagonal with respect to an orthonormal basis
$\{e_j\}_{j=0}^{\infty}$ of $\mathcal H$.
Write
\[
De_j=z_je_j,\qquad
g=\sum_{j=0}^{\infty}a_je_j.
\]
By the characterization of Carleson frames,
$Z=\{z_j\}_{j=0}^{\infty}$ is a Carleson
interpolating sequence and
$|a_j|\asymp\sqrt{1-|z_j|^2}$.
Since $G$ is a dual of $F$, we have
\[
x=\sum_{k=0}^{\infty}
\langle x,f_k\rangle D^kg,
\qquad x\in\mathcal H.
\]
Taking the inner product with $e_j$, we obtain
\[
\langle x,e_j\rangle
=a_j\sum_{k=0}^{\infty}
z_j^k\langle x,f_k\rangle,
\]
which proves (ii).

$(ii)\Rightarrow(iii)$.
Define $V:\mathcal H\to\ell^2(\mathbb N_0)$ by $Vx=(\langle x,e_j\rangle)_{j=0}^{\infty}.$
Since $\{e_j\}_{j=0}^{\infty}$ is an
orthonormal basis, $V$ is unitary.
Moreover, condition (ii) gives
\[
A_{Z,a}U_Fx
=
\left(
a_j\sum_{k=0}^{\infty}
\langle x,f_k\rangle z_j^k
\right)_{j=0}^{\infty}
=Vx.
\]
Hence $A_{Z,a}U_F$ is unitary.

$(iii)\Rightarrow(iv)$.
Let $V=A_{Z,a}U_F$, which is unitary
by assumption, and define
$e_j=V^*\delta_j$, where
$\{\delta_j\}_{j=0}^{\infty}$ is the
standard orthonormal basis of
$\ell^2(\mathbb N_0)$.
Then $\{e_j\}_{j=0}^{\infty}$ is an
orthonormal basis of $\mathcal H$, and
\[
a_j\sum_{k=0}^{\infty}
z_j^k\langle e_i,f_k\rangle
=(Ve_i)_j=\delta_{ij}.
\]
Thus (iv) holds.

$(iv)\Rightarrow(ii)$.
For each $j\geq0$, the mapping
\[
x\longmapsto
\sum_{k=0}^{\infty}
z_j^k\langle x,f_k\rangle
\]
is a bounded linear functional on $\mathcal H$,
because $F$ is a Bessel sequence and
$(z_j^k)_{k=0}^{\infty}\in\ell^2$.
Condition (iv) shows that this functional
agrees with
$x\mapsto\langle x,e_j\rangle/a_j$
on an orthonormal basis. By linearity
and continuity, the equality holds for
every $x\in\mathcal H$. Hence (ii) follows.

$(ii)\Rightarrow(i)$.
Since $Z$ is a Carleson interpolating
sequence and
$|a_j|\asymp\sqrt{1-|z_j|^2}$,
the sequence $G=\{D^kg\}_{k=0}^{\infty}$
is a Carleson frame.
For every $x\in\mathcal H$, condition (ii)
implies
\[
\left\langle
\sum_{k=0}^{\infty}
\langle x,f_k\rangle D^kg,e_j
\right\rangle
=a_j\sum_{k=0}^{\infty}
z_j^k\langle x,f_k\rangle
=\langle x,e_j\rangle.
\]
As $\{e_j\}_{j=0}^{\infty}$ is an
orthonormal basis, it follows that $x=\sum_{k=0}^{\infty}
\langle x,f_k\rangle D^kg.$ Therefore, $G$ is a dual Carleson frame
of $F$.

Finally, we prove $(iii)\Leftrightarrow(v)$.
Since $Z$ is a Carleson interpolating
sequence and
$|a_j|\asymp\sqrt{1-|z_j|^2}$,
the weighted evaluation operator
$A_{Z,a}:H^2(\mathbb D)\to\ell^2(\mathbb N_0)$
is bounded and surjective. Moreover by Lemma \ref{lem:weighted-evaluation},
\[
\ker A_{Z,a}=BH^2(\mathbb D).
\]
If (iii) holds, then
$A_{Z,a}|_{M_F}$ is bijective.
Consequently,
\[
H^2(\mathbb D)
=M_F\oplus\ker A_{Z,a}
=M_F\oplus BH^2(\mathbb D).
\]
Furthermore, since $A_{Z,a}U_F$ is unitary,
the restriction $A_{Z,a}|_{M_F}$ is unitary
when $M_F$ is equipped with the norm
$\|h\|_{M_F}=\|U_F^{-1}h\|_{\mathcal H}$.
Thus (v) follows. Conversely, suppose (v) holds. Since
$U_F:\mathcal H\to M_F$ is unitary with
respect to the transported norm, and
$A_{Z,a}|_{M_F}$ is unitary by assumption,
their composition $A_{Z,a}U_F$ is unitary.
Hence (iii) holds, completing the proof.
\end{proof}

\subsection{Weighted Evaluation Operators}
Let $Z=\{z_j\}_{j=0}^{\infty}\subset\mathbb D$
be a Carleson interpolating sequence. Recall that the weighted evaluation operator
$E_Z:H^2(\mathbb D)\to\ell^2(\mathbb N_0)$ by
\[
E_Zh=
\left(
\sqrt{1-|z_j|^2}\,h(z_j)
\right)_{j=0}^{\infty}.
\]
By the Carleson interpolation theorem,
$E_Z$ is bounded and surjective. Moreover,
if $B_Z$ denotes the Blaschke product
associated with $Z$, then
$\ker E_Z=B_ZH^2(\mathbb D)$. The following characterization expresses
the synthesis operator of a Carleson frame
as the composition of a weighted evaluation
operator and an invertible operator having
mutually orthogonal columns.

\begin{theorem}\label{thm:carleson-factorization}
Let $T\in\mathcal B(H^2(\mathbb D),\mathcal H)$
satisfy $TU_F=I_{\mathcal H}$. Then $T$ is
the synthesis operator of a Carleson dual
frame of $F$ if and only if there exist
a Carleson interpolating sequence
$Z=\{z_j\}_{j=0}^{\infty}$ and a bounded
invertible operator
$V:\ell^2(\mathbb N_0)\to\mathcal H$
such that $T=VE_Z$
and the vectors $\{V\delta_j\}_{j=0}^{\infty}$
are mutually orthogonal, where
$\{\delta_j\}_{j=0}^{\infty}$ is the
standard orthonormal basis of
$\ell^2(\mathbb N_0)$.
\end{theorem}

\begin{proof}
Suppose first that $T=T_G$, where
$G=\{D^kg\}_{k=0}^{\infty}$ is a
Carleson dual of $F$. Write $De_j=z_je_j,\quad
g=\sum_{j=0}^{\infty}a_je_j,$
where $\{e_j\}_{j=0}^{\infty}$ is an
orthonormal basis of $\mathcal H$,
$Z=\{z_j\}_{j=0}^{\infty}$ is a
Carleson interpolating sequence, and $0<c\leq
\frac{|a_j|}{\sqrt{1-|z_j|^2}}
\leq C<\infty.$
For $h\in H^2(\mathbb D)$, the synthesis
operator satisfies $T_Gh=\sum_{j=0}^{\infty}a_jh(z_j)e_j.$
Define $V:\ell^2(\mathbb N_0)\to\mathcal H$
by
\[
V\delta_j=
\frac{a_j}{\sqrt{1-|z_j|^2}}e_j.
\]
The coefficient bounds imply that $V$
is bounded and invertible. Its columns
are mutually orthogonal, and
$T_G=VE_Z$.

Conversely, suppose that $T=VE_Z$,
where $V$ is bounded and invertible
and its columns are mutually orthogonal.
Since $V$ is an isomorphism, there
exist an orthonormal basis
$\{e_j\}_{j=0}^{\infty}$ of $\mathcal H$
and nonzero scalars $\{c_j\}_{j=0}^{\infty}$
such that
\[
V\delta_j=c_je_j,
\qquad
0<c\leq|c_j|\leq C<\infty.
\]
Set
\[
a_j=c_j\sqrt{1-|z_j|^2},
\qquad
De_j=z_je_j.
\]
Since $Z$ satisfies the Blaschke
condition, the vector
$g=\sum_{j=0}^{\infty}a_je_j$
belongs to $\mathcal H$. The coefficient bounds and the
Carleson interpolation condition
imply that $G=\{D^kg\}_{k=0}^{\infty}$
is a Carleson frame. Furthermore,
for every $h\in H^2(\mathbb D)$,
\[
Th=VE_Zh
=\sum_{j=0}^{\infty}a_jh(z_j)e_j
=T_Gh.
\]
Thus $T=T_G$. Since $TU_F=I_{\mathcal H}$,
the frame $G$ is a Carleson dual of $F$.
\end{proof}

\subsection{Orthogonal Evaluation Systems}

We now provide a characterization
of Carleson dual frames directly
in terms of the analysis operator
of the original frame. This
approach avoids fixing the
diagonal operator in advance
and provides an analytic
description of the admissible
interpolation sequences. For each $z\in\mathbb D$, let
$k_z\in H^2(\mathbb D)$ be the
reproducing kernel at $z$, and
define
\[
u_F(z)=U_F^*k_z\in\mathcal H.
\]
Then
\[
\Phi_x(z)=
\sum_{k=0}^{\infty}
\langle x,f_k\rangle z^k
=
\langle x,u_F(z)\rangle,
\qquad x\in\mathcal H.
\]

We also define the kernel
\[
K_F(z,w)=
\langle u_F(w),u_F(z)\rangle,
\qquad z,w\in\mathbb D.
\]
The following theorem characterizes
the existence of a Carleson dual
in terms of complete orthogonal
systems of evaluation vectors.

\begin{theorem}\label{thm:orthogonal-evaluation}
Let $F=\{f_k\}_{k=0}^{\infty}$ be
a frame for $\mathcal H$. Then
$F$ admits a Carleson dual if
and only if there exists a
Carleson interpolating sequence
$Z=\{z_j\}_{j=0}^{\infty}
\subset\mathbb D$ satisfying
the following conditions:

\begin{enumerate}
\item The family
$\{u_F(z_j)\}_{j=0}^{\infty}$
is a complete orthogonal system
in $\mathcal H$.

\item There exist constants
$c,C>0$ such that
\[
\frac{c}{\sqrt{1-|z_j|^2}}
\leq
\|u_F(z_j)\|
\leq
\frac{C}{\sqrt{1-|z_j|^2}},
\qquad j\geq0.
\]
\end{enumerate}

Moreover, for every such sequence
$Z$, the corresponding Carleson
dual is uniquely determined by
\[
g_k=
\sum_{j=0}^{\infty}
\frac{z_j^k}{\|u_F(z_j)\|^2}
u_F(z_j),
\qquad k\geq0.
\]
\end{theorem}

\begin{proof}
Suppose that
$G=\{D^kg\}_{k=0}^{\infty}$
is a Carleson dual of $F$.
Write $De_j=z_je_j,\qquad
g=\sum_{j=0}^{\infty}a_je_j,$
where $\{e_j\}_{j=0}^{\infty}$
is an orthonormal basis,
$Z=\{z_j\}_{j=0}^{\infty}$
is a Carleson interpolating
sequence, and
$|a_j|\asymp\sqrt{1-|z_j|^2}$. Since $G$ is a dual frame of $F$,
for every $x\in\mathcal H$, $x=\sum_{k=0}^{\infty}
\langle x,f_k\rangle D^kg.$
Taking inner products with $e_j$,
we obtain
\[
\langle x,e_j\rangle
=
a_j\Phi_x(z_j)
=
a_j\langle x,u_F(z_j)\rangle.
\]
Since the inner product is
linear in the first variable,
this identity implies $e_j=\overline{a_j}\,u_F(z_j).$
Consequently,
$\{u_F(z_j)\}_{j=0}^{\infty}$
is a complete orthogonal
system in $\mathcal H$. Moreover,
\[
\|u_F(z_j)\|=\frac1{|a_j|}
\asymp\frac1{\sqrt{1-|z_j|^2}}.
\]
This proves the necessity
of both conditions.

Furthermore, $a_je_j=
\dfrac{u_F(z_j)}
{\|u_F(z_j)\|^2}.$
Therefore,
\[
g_k=D^kg
=
\sum_{j=0}^{\infty}
\frac{z_j^k}{\|u_F(z_j)\|^2}
u_F(z_j).
\]

Conversely, suppose that
$Z=\{z_j\}_{j=0}^{\infty}$
satisfies the stated conditions.
Define
\[
e_j=
\frac{u_F(z_j)}{\|u_F(z_j)\|},
\qquad
a_j=\frac1{\|u_F(z_j)\|},
\qquad
De_j=z_je_j.
\]
Then $\{e_j\}_{j=0}^{\infty}$
is an orthonormal basis
of $\mathcal H$, and $|a_j|\asymp\sqrt{1-|z_j|^2}.$
Since $Z$ is a Carleson
interpolating sequence,
$G=\{D^kg\}_{k=0}^{\infty}$,
where $g=\sum_j a_je_j$,
is a Carleson frame.

For every $x\in\mathcal H$,
we have
\[
\begin{aligned}
T_GU_Fx
=\sum_{j=0}^{\infty}
a_j\Phi_x(z_j)e_j
=\sum_{j=0}^{\infty}
\frac{\langle x,u_F(z_j)\rangle}
{\|u_F(z_j)\|^2}
u_F(z_j)
=x,
\end{aligned}
\]
where the last equality follows
from the orthogonal expansion
of $x$ with respect to the
complete orthogonal system
$\{u_F(z_j)\}_{j=0}^{\infty}$.
Thus $G$ is a Carleson dual
of $F$. Finally, the displayed formula
for $g_k$ shows that the
Carleson dual associated with
the zero set $Z$ is unique.
\end{proof}

We next establish a necessary condition for
the existence of a Carleson dual in terms
of the excess of the original frame.

\subsection{Excess and Necessary Conditions}

We next establish a necessary condition for
the existence of a Carleson dual in terms
of the excess of the original frame.

\begin{proposition}\label{thm:carleson-dual-infinite-excess}
Let $F=\{f_k\}_{k=0}^{\infty}$ be a frame
for a separable infinite-dimensional complex
Hilbert space $\mathcal H$. If $F$ admits
a dual Carleson frame, then $\operatorname{exc}(F)=\infty.$
\end{proposition}

\begin{proof}
Let $G=\{D^kg\}_{k=0}^{\infty}$ be a
Carleson dual of $F$. Write $De_j=z_je_j,\quad
g=\sum_{j=0}^{\infty}a_je_j,$
where $\{e_j\}_{j=0}^{\infty}$ is an
orthonormal basis of $\mathcal H$ and
$\{z_j\}_{j=0}^{\infty}$ is a Carleson
interpolating sequence in $\mathbb D$. Identify $\ell^2(\mathbb N_0)$ with
the Hardy space $H^2(\mathbb D)$ through
the unitary correspondence
\[
(c_k)_{k=0}^{\infty}
\longleftrightarrow
h(z)=\sum_{k=0}^{\infty}c_kz^k.
\]
Let $T_G$ denote the synthesis operator
of $G$. For $h\in H^2(\mathbb D)$,
we have
\[
\langle T_Gh,e_j\rangle
=a_jh(z_j),\qquad j\geq0.
\]
It follows that
\[
\ker T_G
=
\{h\in H^2(\mathbb D):
h(z_j)=0\text{ for every }j\geq0\}.
\]

Since $\{z_j\}_{j=0}^{\infty}$ is a
Carleson interpolating sequence, it
satisfies the Blaschke condition.
Let $B$ be the Blaschke product
associated with $\{z_j\}_{j=0}^{\infty}$.
Then $\ker T_G=BH^2(\mathbb D).$
In particular, $\dim\ker T_G=\infty.$ Since $G$ is a dual frame of $F$, we have,
\[
\ell^2(\mathbb N_0)
=
\operatorname{ran}U_F
\oplus\ker T_G.
\]
Thus $\operatorname{codim}\operatorname{ran}U_F
=\dim\ker T_G=\infty.$ Since $\ker T_F
=
(\operatorname{ran}U_F)^\perp,$
we conclude that
\[
\operatorname{exc}(F)
=\dim\ker T_F
=\infty.
\]
\end{proof}

The following example shows that the converse of
Proposition~\ref{thm:carleson-dual-infinite-excess}
does not hold in general.

\begin{example}\label{eg3.7}
Let $\mathcal H=\ell^2(\mathbb N_0)$, and let
$\{e_n\}_{n=0}^{\infty}$ be its standard orthonormal
basis. Consider the sequence $F=\{f_k\}_{k=0}^{\infty}$
defined by
\[
f_{2n}=f_{2n+1}=e_n,\qquad n\geq 0.
\]
Then $F$ is a tight frame for $\mathcal H$ with
frame bound $2$. Moreover,
\[
\operatorname{exc}(F)=\infty.
\]
Indeed, for every $n\geq 0$, the sequence
$\delta_{2n}-\delta_{2n+1}$ belongs to
$\ker T_F$, and these sequences are linearly
independent.

We claim that $F$ does not admit a Carleson
dual. Suppose, on the contrary, that
$G=\{g_k\}_{k=0}^{\infty}$ is a Carleson
dual of $F$. Then there exist a diagonal
operator $D$ and a vector $g\in\mathcal H$
such that
\[
g_k=D^kg,\qquad k\geq 0,
\]
where $De_j=z_je_j$ with $|z_j|<1$.
Writing $g=\sum_{j=0}^{\infty}a_je_j$,
we obtain
\[
\|D^kg\|^2
=\sum_{j=0}^{\infty}
|a_j|^2|z_j|^{2k}
\longrightarrow 0
\]
as $k\to\infty$, by the dominated
convergence theorem.

On the other hand, since $G$ is a dual
frame of $F$, the reconstruction formula
gives
\[
e_n=g_{2n}+g_{2n+1},
\qquad n\geq 0.
\]
Consequently,
\[
1=\|e_n\|
\leq \|g_{2n}\|+\|g_{2n+1}\|
\longrightarrow 0,
\]
which is a contradiction. Therefore,
$F$ has infinite excess but does not
admit a Carleson dual.
\end{example}

\subsection{Carleson Frames and Group Representations}

Frames generated by unitary group representations
constitute an important class of structured frames
in Hilbert spaces. Their algebraic structure allows
the properties of the associated analysis, synthesis,
and frame operators to be studied through the
underlying group action. In this subsection, we
recall some basic properties of group-generated
frames and investigate their relationship with
Carleson frames and their duals.

Let $\Gamma$ be a countable discrete group with
identity element $e$, and let $\mathcal H$ be a
separable complex Hilbert space. A unitary
representation of $\Gamma$ on $\mathcal H$ is a
homomorphism
$\pi:\Gamma\to\mathcal U(\mathcal H)$,
where $\mathcal U(\mathcal H)$ denotes the group
of unitary operators on $\mathcal H$. Thus,
$\pi(e)=I_{\mathcal H}$ and
$\pi(\gamma_1\gamma_2)
=\pi(\gamma_1)\pi(\gamma_2)$
for all $\gamma_1,\gamma_2\in\Gamma$.

For a fixed vector $f\in\mathcal H$, consider
the orbit
\[
F=\{\pi(\gamma)f:\gamma\in\Gamma\}.
\]
If $F$ satisfies the frame inequalities, it is
called a group-generated frame. Its analysis
operator $U_F:\mathcal H\to\ell^2(\Gamma)$
is given by
\[
(U_Fx)(\gamma)
=\langle x,\pi(\gamma)f\rangle,
\qquad x\in\mathcal H.
\]
The corresponding frame operator is
$S_F=U_F^*U_F$.

The left regular representation
$\lambda:\Gamma\to\mathcal U(\ell^2(\Gamma))$
is defined by
\[
(\lambda(\gamma)c)(\eta)
=c(\gamma^{-1}\eta),
\qquad c\in\ell^2(\Gamma).
\]
An important feature of group-generated frames
is that their analysis operators intertwine
the original representation with the left
regular representation. Moreover, their frame
operators commute with the group action.
These properties are summarized in the
following proposition.
\begin{proposition}
Let $\Gamma$ be a countable discrete group and let
$\pi:\Gamma\to\mathcal U(\mathcal H)$ be a unitary
representation. Suppose that
$F=\{\pi(\gamma)f\}_{\gamma\in\Gamma}$ is a frame
for $\mathcal H$ with analysis operator $U_F$
and frame operator $S_F$. Then
\[
U_F\pi(\gamma)=\lambda(\gamma)U_F,
\qquad \gamma\in\Gamma,
\]
where $\lambda$ denotes the left regular representation
of $\Gamma$ on $\ell^2(\Gamma)$. Moreover,
\[
S_F\pi(\gamma)=\pi(\gamma)S_F,
\qquad \gamma\in\Gamma.
\]
\end{proposition}

\begin{proof}
For any $x\in\mathcal H$ and $\gamma,\eta\in\Gamma$,
we have
\[
\begin{aligned}
(U_F\pi(\gamma)x)(\eta)
&=\langle\pi(\gamma)x,\pi(\eta)f\rangle\\
&=\langle x,\pi(\gamma^{-1}\eta)f\rangle\\
&=(\lambda(\gamma)U_Fx)(\eta).
\end{aligned}
\]
Thus $U_F\pi(\gamma)=\lambda(\gamma)U_F$.
Taking adjoints, we obtain
\[
T_F\lambda(\gamma)=\pi(\gamma)T_F.
\]
Consequently,
\[
\begin{aligned}
S_F\pi(\gamma)
&=T_FU_F\pi(\gamma)\\
&=T_F\lambda(\gamma)U_F\\
&=\pi(\gamma)T_FU_F\\
&=\pi(\gamma)S_F.
\end{aligned}
\]
This completes the proof.
\end{proof}

We next examine how the orbit structure of
group-generated frames interacts with the
properties of Carleson frames. A fundamental
difference between these two classes is that
unitary operators preserve the norm of every
vector, whereas the iterates defining a
Carleson frame converge strongly to zero.
This distinction imposes a restriction on
the possible group representations of
Carleson frames.

For the study of Carleson duals, we identify
$\ell^2(\Gamma)$ with $H^2(\mathbb D)$ through
a fixed enumeration
$\nu:\mathbb N_0\to\Gamma$. For each
$z\in\mathbb D$, define
\[
u_F(z)=
\sum_{k=0}^{\infty}
\overline z^{\,k}\pi(\nu(k))f.
\]
The series converges in norm, since the orbit
is a Bessel sequence and
$(z^k)_{k\geq0}\in\ell^2$.
Moreover, if $k_z$ denotes the reproducing
kernel of $H^2(\mathbb D)$, then
$u_F(z)=U_F^*k_z$.

These evaluation vectors provide a connection
between the group representation and Carleson
interpolation. In particular, their orthogonality
and completeness determine whether the
group-generated frame admits a Carleson dual.
The following theorem summarizes these
structural properties.

\begin{theorem}\label{thm:group-carleson-structure}
Let $\mathcal H$ be a separable
infinite-dimensional complex Hilbert space.
Then the following statements hold.

\begin{enumerate}
\item[(i)]
Every Carleson frame
$G=\{D^kg\}_{k=0}^{\infty}$ satisfies
$\|D^kg\|\to0$ as $k\to\infty$.
Consequently, no Carleson frame can be
represented as a finite union of unitary
group orbits.

\item[(ii)]
Let $\Gamma$ be a countably infinite
discrete group and let
$F=\{\pi(\nu(k))f\}_{k=0}^{\infty}$
be a group-generated frame.
Then $F$ admits a Carleson dual if and
only if there exists a Carleson
interpolating sequence
$Z=\{z_j\}_{j=1}^{\infty}$ such that
$\{u_F(z_j)\}_{j=1}^{\infty}$ is a
complete orthogonal system in
$\mathcal H$ satisfying
\[
\|u_F(z_j)\|\asymp
(1-|z_j|^2)^{-1/2}.
\]
In this case, the corresponding
Carleson dual is given by
\[
g_k=\sum_{j=1}^{\infty}
\frac{z_j^k}{\|u_F(z_j)\|^2}
u_F(z_j),\qquad k\geq0.
\]
\end{enumerate}
\end{theorem}

\begin{proof}
(i) Since $G$ is a Carleson frame,
there exist an orthonormal basis
$\{e_j\}_{j=1}^{\infty}$ of
$\mathcal H$ and a Carleson
interpolating sequence
$Z=\{z_j\}_{j=1}^{\infty}
\subset\mathbb D$ such that
$De_j=z_je_j$.

Writing $g=\sum_{j=1}^{\infty}a_je_j$,
we have
\[
\|D^kg\|^2
=\sum_{j=1}^{\infty}
|a_j|^2|z_j|^{2k}.
\]
Since $|z_j|<1$ for every $j$
and $(a_j)\in\ell^2$, the
dominated convergence theorem
implies that $\|D^kg\|\to0$.

Suppose that $G$ can be represented
as a finite union of unitary
group orbits
\[
G=\bigcup_{r=1}^{m}
\{\rho(\gamma)h_r:\gamma\in\Lambda\},
\]
where $\rho$ is a unitary
representation of a countable
discrete group $\Lambda$.

For every $\gamma\in\Lambda$,
\[
\|\rho(\gamma)h_r\|=\|h_r\|.
\]
Since there are only finitely
many generators, the norms of
all nonzero vectors in this union
are bounded below by
\[
\min\{\|h_r\|:h_r\neq0\}>0.
\]
This contradicts $\|D^kg\|\to0$,
because every vector $D^kg$ is
nonzero. Hence the claimed
representation is impossible.

(ii) Let $U_F:\mathcal H\to H^2(\mathbb D)$
be the analysis operator of $F$.
For each $z\in\mathbb D$, let
\[
k_z(w)=\frac{1}{1-\overline zw}
\]
denote the reproducing kernel of
$H^2(\mathbb D)$.

Since
$k_z=\sum_{k=0}^{\infty}
\overline z^{\,k}w^k$,
we obtain
\[
U_F^*k_z
=\sum_{k=0}^{\infty}
\overline z^{\,k}\pi(\nu(k))f.
\]
The series converges in norm
because $U_F^*$ is bounded.

Suppose first that $F$ admits
a Carleson dual
$G=\{D^kg\}_{k=0}^{\infty}$,
where $De_j=z_je_j$ and
$Z=\{z_j\}$ is Carleson
interpolating. Writing $g=\sum_j a_je_j$,
the synthesis operator of $G$
satisfies
\[
T_Gh=\sum_{j=1}^{\infty}
a_jh(z_j)e_j,
\qquad h\in H^2(\mathbb D).
\]
Since $T_GU_F=I_{\mathcal H}$,
we have
\[
x=\sum_{j=1}^{\infty}
a_j(U_Fx)(z_j)e_j,
\qquad x\in\mathcal H.
\]
Now $(U_Fx)(z_j)=\langle x,u_j\rangle,
\quad u_j=U_F^*k_{z_j}.$ Consequently,
\[
x=\sum_{j=1}^{\infty}
a_j\langle x,u_j\rangle e_j.
\]
Applying this identity to $x=e_m$
and using uniqueness of the
orthonormal expansion gives
\[
a_j\langle e_m,u_j\rangle
=\delta_{jm}.
\]
It follows that $u_j=\frac{1}{\overline{a_j}}e_j.$
Thus $\{u_j\}$ is a complete
orthogonal system. Moreover,
the Carleson-frame coefficient
condition
\[
|a_j|\asymp\sqrt{1-|z_j|^2}
\]
implies
\[
\|u_j\|\asymp
(1-|z_j|^2)^{-1/2}.
\]

Conversely, suppose that there
exists a Carleson interpolating
sequence $Z=\{z_j\}$ for which
$\{u_j\}$ is complete and
orthogonal and satisfies the
stated norm estimates.

Set
\[
e_j=\frac{u_j}{\|u_j\|},
\quad
a_j=\frac{1}{\|u_j\|},
\]
and define $De_j=z_je_j,\quad
g=\sum_{j=1}^{\infty}a_je_j.$
Since $|a_j|\asymp\sqrt{1-|z_j|^2},$
the standard Carleson-frame
characterization shows that
$G=\{D^kg\}_{k=0}^{\infty}$
is a frame.

For $x\in\mathcal H$, we have
\[
\begin{aligned}
T_GU_Fx
&=\sum_{j=1}^{\infty}
a_j(U_Fx)(z_j)e_j =\sum_{j=1}^{\infty}
\frac{\langle x,u_j\rangle}
{\|u_j\|^2}u_j
=x,
\end{aligned}
\]
where the last equality follows
from the completeness and
orthogonality of $\{u_j\}$.
Hence $G$ is a Carleson dual of $F$. Finally,
\[
D^kg
=\sum_{j=1}^{\infty}
\frac{z_j^k}{\|u_j\|^2}u_j.
\]
The uniqueness assertion follows
because the duality relation
determines the coefficient of
each eigenvector for the fixed
diagonal operator $D$.
\end{proof}

\begin{example}\label{ex:group-infinite-excess}
Let $\Gamma=\mathbb Z\times\mathbb Z_2$
and $\mathcal H=\ell^2(\mathbb Z)$.
Define
\[
\pi(n,\varepsilon)e_m=e_{m+n},
\qquad (n,\varepsilon)\in\Gamma.
\]
Then $\pi$ is a unitary representation.
For $f=e_0$, the orbit
\[
F=\{\pi(n,\varepsilon)f:
(n,\varepsilon)\in\Gamma\}
\]
consists of two copies of each
vector of the standard orthonormal
basis. For every $x\in\mathcal H$,
\[
\sum_{(n,\varepsilon)\in\Gamma}
|\langle x,\pi(n,\varepsilon)f\rangle|^2
=2\|x\|^2.
\]
Thus \(F\) is a tight frame with frame bound \(2\) and infinite excess. If the orbit is enumerated so that \(f_{2j}=f_{2j+1}=e_{\sigma(j)}\), where \(\sigma:\mathbb N_0\to\mathbb Z\) is a bijection, then the argument of Example \ref{eg3.7} shows that \(F\) admits no Carleson dual. Consequently, even a group-generated tight frame with infinite excess need not admit a Carleson dual.
\end{example}

\begin{example}\label{ex:diagonal-carleson-frame}
Let $\mathcal H=\ell^2(\mathbb N)$
with standard orthonormal basis
$\{e_j\}_{j=1}^{\infty}$. Set
\[
z_j=1-2^{-j},
\qquad
De_j=z_je_j,
\]
and let
\[
g=\sum_{j=1}^{\infty}
\sqrt{1-z_j^2}\,e_j.
\]
The sequence $Z=\{z_j\}$ is
Carleson interpolating, and the
coefficients of $g$ satisfy
\[
\frac{|\langle g,e_j\rangle|}
{\sqrt{1-|z_j|^2}}=1.
\]
Consequently, $G=\{D^kg\}_{k=0}^{\infty}$
is a Carleson frame for $\mathcal H$.

Furthermore,
\[
\|D^kg\|^2
=\sum_{j=1}^{\infty}
(1-z_j^2)z_j^{2k}
\longrightarrow0.
\]
Thus $G$ provides an explicit
Carleson frame which cannot be
generated by a unitary group
representation.
\end{example}

\section{Extremal Properties of Carleson
Frames and Their Duals}

We now investigate the extremal structure of Carleson
frames generated by a fixed diagonal operator. Let
$\mathcal H$ be a separable infinite-dimensional
complex Hilbert space with orthonormal basis
$\{e_j\}_{j=0}^{\infty}$, and let
$D\in\mathcal B(\mathcal H)$ be defined by
$De_j=z_je_j$, where
$Z=\{z_j\}_{j=0}^{\infty}\subset\mathbb D$
is a Carleson interpolating sequence. For this fixed operator $D$, consider the set
\[
\mathcal C(D)=
\left\{
g\in\mathcal H:
\{D^kg\}_{k=0}^{\infty}
\text{ is a Carleson frame for }\mathcal H
\right\}.
\]
By the characterization of Carleson frames,
a vector $g=\sum_{j=0}^{\infty}a_je_j$
belongs to $\mathcal C(D)$ if and only if
there exist constants $c,C>0$ such that
\[
0<c\leq
\frac{|a_j|}{\sqrt{1-|z_j|^2}}
\leq C<\infty,
\qquad j\geq0.
\]

Recall that a point $g$ of a subset
$\mathcal A$ of a vector space is called
\emph{midpoint-extreme} if
$g=(g_1+g_2)/2$ with $g_1,g_2\in\mathcal A$
implies $g_1=g_2=g$. When $\mathcal A$
is convex, this agrees with the usual
notion of an extreme point. Since
$\mathcal C(D)$ need not be convex, we
use midpoint-extremality to describe
its extremal structure.

The following result shows that every
Carleson frame generated by $D$ admits
a nontrivial decomposition into two
Carleson frames generated by the same
operator.

\begin{theorem}\label{thm:extreme-carleson}
Let $\mathcal H$ be a separable
infinite-dimensional complex Hilbert
space, and let $D\in\mathcal B(\mathcal H)$
be a diagonal operator satisfying
$De_j=z_je_j$, where
$\{e_j\}_{j=0}^{\infty}$ is an
orthonormal basis of $\mathcal H$
and $Z=\{z_j\}_{j=0}^{\infty}
\subset\mathbb D$ is a Carleson
interpolating sequence. Then
$\mathcal C(D)$ has no midpoint-extreme
points.
\end{theorem}

\begin{proof}
Let $g\in\mathcal C(D)$ and write
$g=\sum_{j=0}^{\infty}a_je_j$.
By the characterization of Carleson
frames, there exist constants $c,C>0$
such that
\[
c\sqrt{1-|z_j|^2}
\leq |a_j|
\leq C\sqrt{1-|z_j|^2},
\qquad j\geq0.
\]
In particular, $a_j\neq0$ for every
$j\geq0$.

Fix $0<\varepsilon<1$ and define
\[
g_+=g+\varepsilon a_0e_0,
\qquad
g_-=g-\varepsilon a_0e_0.
\]
Writing
$g_{\pm}=\sum_{j=0}^{\infty}
a_j^{\pm}e_j$, we have
\[
a_j^{\pm}=
\begin{cases}
(1\pm\varepsilon)a_0, & j=0,\\
a_j, & j\geq1.
\end{cases}
\]
Consequently, for every $j\geq0$,
\[
(1-\varepsilon)c
\leq
\frac{|a_j^{\pm}|}
{\sqrt{1-|z_j|^2}}
\leq
(1+\varepsilon)C.
\]
Since $Z$ is a Carleson interpolating
sequence, the characterization of
Carleson frames implies that both
$\{D^kg_+\}_{k=0}^{\infty}$ and
$\{D^kg_-\}_{k=0}^{\infty}$ are
Carleson frames for $\mathcal H$.
Thus $g_+,g_-\in\mathcal C(D)$.

Moreover,
\[
g=\frac{g_++g_-}{2},
\qquad
g_+-g_-=2\varepsilon a_0e_0\neq0.
\]
Hence $g$ is not midpoint-extreme
in $\mathcal C(D)$. Since $g$ was
arbitrary, $\mathcal C(D)$ has no
midpoint-extreme points.
\end{proof}

We now investigate the extreme points of the set of
Carleson dual frames of a fixed frame. Let
$F=\{f_k\}_{k=0}^{\infty}$ be a frame for a
separable infinite-dimensional complex Hilbert
space $\mathcal H$, and define
\[
\mathcal D_{\mathrm C}(F)
=
\left\{
G=\{g_k\}_{k=0}^{\infty}:
G \text{ is a Carleson dual frame of }F
\right\}.
\]
Since the class of Carleson frames is not
necessarily convex, we consider midpoint-extreme
points of $\mathcal D_{\mathrm C}(F)$.

Recall that every Carleson frame
$G=\{D^kg\}_{k=0}^{\infty}$ admits a
representation
\[
D e_j=z_j e_j,\qquad
g=\sum_{j=0}^{\infty}a_j e_j,
\]
where $\{e_j\}_{j=0}^{\infty}$ is an
orthonormal basis, $\{z_j\}_{j=0}^{\infty}$
is a Carleson interpolating sequence,
and $|a_j|\asymp\sqrt{1-|z_j|^2}$.
Consequently, its synthesis operator can
be expressed as
\[
T_Gh=\sum_{j=0}^{\infty}h(z_j)v_j,
\qquad h\in H^2(\mathbb D),
\]
where $v_j=a_je_j$. In particular, the
vectors $\{v_j\}_{j=0}^{\infty}$ are
nonzero, mutually orthogonal, and complete
in $\mathcal H$.

This representation provides a useful
rigidity property. Although different
Carleson frames may be generated by
different diagonal operators, their
synthesis operators cannot satisfy a
nontrivial midpoint relation while
remaining duals of the same frame.

\begin{theorem}\label{thm:extreme-carleson-duals}
Let $F=\{f_k\}_{k=0}^{\infty}$ be a frame
for a separable infinite-dimensional complex
Hilbert space $\mathcal H$. Then every
element of $\mathcal D_{\mathrm C}(F)$
is midpoint-extreme. Equivalently, if
$G,G_1,G_2\in\mathcal D_{\mathrm C}(F)$
satisfy
\[
G=\frac{G_1+G_2}{2},
\]
then $G_1=G_2=G$.
\end{theorem}

\begin{proof}
Let $G,G_1,G_2\in\mathcal D_{\mathrm C}(F)$
and suppose that
\[
T_G=\frac{T_{G_1}+T_{G_2}}{2}.
\]
Let $Z,Z_1,Z_2$ denote the corresponding
Carleson interpolating sequences.
For $i=1,2$, write
\[
T_{G_i}h
=
\sum_{z\in Z_i}h(z)v_i(z),
\qquad h\in H^2(\mathbb D),
\]
and similarly,
\[
T_Gh=\sum_{z\in Z}h(z)v(z).
\]
Here the coefficient vectors associated
with each individual frame are nonzero,
mutually orthogonal, and complete in
$\mathcal H$.

Extend $v,v_1,v_2$ by zero outside their
respective interpolation sequences.
Since the union $Z\cup Z_1\cup Z_2$
is a Blaschke sequence after removing
repetitions, for every point $w$ in
this union there exists a function
$h_w\in H^2(\mathbb D)$ which vanishes
at all other points of the union and
satisfies $h_w(w)\neq0$.

Applying the midpoint identity to $h_w$
gives
\[
2v(w)=v_1(w)+v_2(w),
\qquad
w\in Z\cup Z_1\cup Z_2.
\]

We first show that
$Z_1\cup Z_2\subseteq Z$.
Suppose that $w\notin Z$ belongs to
$Z_1\cup Z_2$. Then
\[
v_1(w)+v_2(w)=0.
\]
Since the coefficient vectors are
nonzero on their respective sequences,
$w$ belongs to both $Z_1$ and $Z_2$,
and
\[
v_1(w)=-v_2(w)\neq0.
\]
For every $z\in Z$, orthogonality of
the coefficient vectors gives
\[
\langle v_1(w),v_1(z)\rangle=0,
\qquad
\langle v_2(w),v_2(z)\rangle=0.
\]
Since
$2v(z)=v_1(z)+v_2(z)$, we obtain
\[
\langle v_1(w),v(z)\rangle=0,
\qquad z\in Z.
\]
But $\{v(z):z\in Z\}$ is complete in
$\mathcal H$, so $v_1(w)=0$, a
contradiction. Hence
\[
Z_1\cup Z_2\subseteq Z.
\]

We next prove that $Z\subseteq Z_1$.
Suppose that $z\in Z\setminus Z_1$.
Then
\[
v_1(z)=0,\qquad v_2(z)=2v(z)\neq0.
\]
For every $w\in Z$, $w\neq z$,
orthogonality gives
\[
\langle v(w),v(z)\rangle=0,
\qquad
\langle v_2(w),v(z)\rangle=0.
\]
Using $v_1(w)=2v(w)-v_2(w)$,
we obtain
\[
\langle v_1(w),v(z)\rangle=0.
\]
Since $Z_1\subseteq Z$ and
$z\notin Z_1$, every coefficient
vector of $G_1$ is orthogonal to
$v(z)$. This contradicts the
completeness of the coefficient
vectors of $G_1$. Therefore,
$Z\subseteq Z_1$.

By symmetry, $Z\subseteq Z_2$.
Consequently,
\[
Z=Z_1=Z_2.
\]

Finally, since $G$ and $G_1$ are dual frames of $F$,
we have $T_GU_F=T_{G_1}U_F=I_{\mathcal H}$.
Fix $z\in Z$ and take $x=v(z)$. By the
orthogonality of $\{v(w)\}_{w\in Z}$ and the
reconstruction identity for $G$, we obtain
$(U_Fx)(w)=\delta_{zw}$. Consequently,
\[
v(z)=T_{G_1}U_Fx=v_1(z).
\]
Thus $T_{G_1}=T_G$. Similarly,
$T_{G_2}=T_G$, and hence $G_1=G_2=G$.

\end{proof}

\begin{theorem}\label{thm:carleson-finite-extreme}
Let $F$ be a frame for a separable
infinite-dimensional complex Hilbert space
$\mathcal H$. Suppose that
$G,G_1,\ldots,G_m\in\mathcal D_{\mathrm C}(F)$
satisfy
\[
T_G=\sum_{i=1}^m t_iT_{G_i},
\qquad
t_i>0,\qquad
\sum_{i=1}^m t_i=1.
\]
Then $G_1=\cdots=G_m=G$.
\end{theorem}

\begin{proof}[\textbf{Sketch of the proof}]
Let $Z,Z_1,\ldots,Z_m$ be the corresponding
Carleson interpolating sequences, and write
\[
T_Gh=\sum_{z\in Z}h(z)v(z),
\qquad
T_{G_i}h=\sum_{z\in Z_i}h(z)v_i(z).
\]
As in the proof of Theorem~\ref{thm:extreme-carleson-duals},
interpolation on the finite union of these
sequences yields
\[
v(w)=\sum_{i=1}^m t_iv_i(w),
\]
where the coefficient vectors are extended
by zero outside their respective sequences. For $w\in Z_i$, the duality identity gives
$\langle u_F(w),v_i(w)\rangle=1$.
Since all $t_i>0$, taking inner products
with $u_F(w)$ shows that
$Z_i\subseteq Z$ for every $i$.
Consequently,
$\ker T_G\subseteq\ker T_{G_i}$.
As all these operators are left inverses
of $U_F$, they agree on both
$\operatorname{ran}U_F$ and $\ker T_G$.
Hence $T_{G_i}=T_G$ for every $i$,
as required.
\end{proof}

\begin{example}
Let $\mathcal H=\ell^2(\mathbb N)$ with its
standard orthonormal basis $\{e_j\}_{j=1}^{\infty}$.
Consider
\[
z_j=1-2^{-j},\qquad
De_j=z_je_j,\qquad
g=\sum_{j=1}^{\infty}\sqrt{1-z_j^2}\,e_j.
\]
As observed in Example 2.8, the sequence
$G=\{D^kg\}_{k=0}^{\infty}$ is a Carleson
frame for $\mathcal H$.

Fix $0<\varepsilon<1$ and define
\[
g_{\pm}
=
g\pm\varepsilon\sqrt{1-z_1^2}\,e_1.
\]
The coefficients of $g_{\pm}$ satisfy
\[
\frac{|\langle g_{\pm},e_j\rangle|}
{\sqrt{1-z_j^2}}
=
\begin{cases}
1\pm\varepsilon,&j=1,\\
1,&j\geq2.
\end{cases}
\]
Consequently, both
$G_{\pm}=\{D^kg_{\pm}\}_{k=0}^{\infty}$
are Carleson frames. Moreover,
\[
g=\frac{g_++g_-}{2},
\qquad
g_+\neq g_-.
\]
This explicitly illustrates Theorem 4.1.

Now let $F=\{S_G^{-1}D^kg\}_{k=0}^{\infty}$
be the canonical dual of $G$. Then
\[
T_GU_F=I_{\mathcal H},
\]
so $G\in\mathcal D_{\mathrm C}(F)$.

Although
\[
T_G=\frac{T_{G_+}+T_{G_-}}{2},
\]
the frames $G_+$ and $G_-$ are not duals
of $F$. Indeed, if $P_1$ denotes the
orthogonal projection onto
$\operatorname{span}\{e_1\}$, then
\[
T_{G_{\pm}}
=
(I_{\mathcal H}\pm\varepsilon P_1)T_G,
\]
and hence
\[
T_{G_{\pm}}U_F
=
I_{\mathcal H}\pm\varepsilon P_1
\neq I_{\mathcal H}.
\]
Thus the midpoint decomposition of $G$
within the class of Carleson frames does
not yield a midpoint decomposition within
$\mathcal D_{\mathrm C}(F)$. In fact, Theorems 4.2 and 4.3 imply that
if $H_1,\ldots,H_m\in\mathcal D_{\mathrm C}(F)$
and
\[
T_G=\sum_{i=1}^{m}t_iT_{H_i},
\qquad
t_i>0,\qquad
\sum_{i=1}^{m}t_i=1,
\]
then necessarily $H_1=\cdots=H_m=G.$
Hence this example illustrates the
difference between the absence of
midpoint-extreme points in $\mathcal C(D)$
and the convex rigidity of Carleson
duals of a fixed frame.
\end{example}

\section{Uniqueness and Rigidity of Carleson Dual Frames}

We next investigate the extremal structure of the
set of Carleson dual frames associated with a fixed
frame. Let $F=\{f_k\}_{k=0}^{\infty}$ be a frame
for a separable infinite-dimensional complex Hilbert
space $\mathcal H$. We denote by
\[
\mathcal D_{\mathrm C}(F)
=
\left\{
\{D^kg\}_{k=0}^{\infty}:
\{D^kg\}_{k=0}^{\infty}
\text{ is a Carleson dual of }F
\right\}
\]
the set of all Carleson dual frames of $F$.

Unlike the set of all dual frames, the set
$\mathcal D_{\mathrm C}(F)$ need not be convex.
Indeed, the average of two diagonal operator-orbit
frames need not admit a diagonal operator-orbit
representation. Therefore, we investigate its
midpoint-extreme points.

We first establish that, once the diagonal
operator is fixed, the generating vector of
a Carleson dual is uniquely determined by
the original frame.

\begin{proposition}\label{thm:unique-carleson-dual}
Let $F=\{f_k\}_{k=0}^{\infty}$ be a frame
for a separable infinite-dimensional complex
Hilbert space $\mathcal H$, and let
$D\in\mathcal B(\mathcal H)$ be a diagonal
operator satisfying
\[
De_j=z_je_j,\qquad j\geq0,
\]
where $\{e_j\}_{j=0}^{\infty}$ is an
orthonormal basis of $\mathcal H$ and
$\{z_j\}_{j=0}^{\infty}\subset\mathbb D$
is a Carleson interpolating sequence.
Then there exists at most one vector
$g\in\mathcal H$ such that
$\{D^kg\}_{k=0}^{\infty}$ is a
Carleson dual of $F$.
\end{proposition}

\begin{proof}
Suppose that $g,h\in\mathcal H$ are such that
both $G=\{D^kg\}_{k=0}^{\infty}$ and
$H=\{D^kh\}_{k=0}^{\infty}$ are
Carleson dual frames of $F$. Write $g=\sum_{j=0}^{\infty}a_je_j,
\quad
h=\sum_{j=0}^{\infty}b_je_j.$
Since $G$ and $H$ are dual frames of $F$,
for every $x\in\mathcal H$,
\[
x=\sum_{k=0}^{\infty}
\langle x,f_k\rangle D^kg
=
\sum_{k=0}^{\infty}
\langle x,f_k\rangle D^kh.
\]
Taking inner products with $e_j$, we obtain
\[
a_j\Phi_x(z_j)
=
b_j\Phi_x(z_j)
=
\langle x,e_j\rangle,\quad \text{where}\;\Phi_x(z)=
\sum_{k=0}^{\infty}
\langle x,f_k\rangle z^k.
\]

In particular, choosing $x=e_j$ gives $a_j\Phi_{e_j}(z_j)
=
b_j\Phi_{e_j}(z_j)=1.$
Thus $\Phi_{e_j}(z_j)\neq0$, and hence
$a_j=b_j$ for every $j\geq0$.
Consequently, $g=h$, which completes
the proof.
\end{proof}

For a fixed diagonal operator $D$, define
\[
\mathcal D_{\mathrm C}(F;D)
=
\left\{
\{D^kg\}_{k=0}^{\infty}:
\{D^kg\}_{k=0}^{\infty}
\text{ is a Carleson dual of }F
\right\}.
\]

The preceding theorem immediately gives
the following consequence.

\begin{corollary}\label{cor:fixed-D-extreme}
Let $F$ and $D$ satisfy the hypotheses
of Proposition~\ref{thm:unique-carleson-dual}.
Then $\mathcal D_{\mathrm C}(F;D)$
is either empty or a singleton.
In particular, whenever it is nonempty,
its unique element is an extreme point
of $\mathcal D_{\mathrm C}(F;D)$.
\end{corollary}

\begin{proof}
By Proposition~\ref{thm:unique-carleson-dual},
there is at most one generating vector
$g\in\mathcal H$ for which
$\{D^kg\}_{k=0}^{\infty}$ is a
Carleson dual of $F$.
Hence $\mathcal D_{\mathrm C}(F;D)$
contains at most one element.
The conclusion follows.
\end{proof}

\subsection{Rigidity of Synthesis Kernels}

We next show that the synthesis kernel
uniquely determines a Carleson dual frame
of a fixed frame. In fact, the result
holds for arbitrary dual frames.

\begin{proposition}\label{thm:carleson-kernel-inclusion}
Let $F$ be a frame for $\mathcal H$, and
let $G,H\in\mathcal D_{\mathrm C}(F)$.
If $\ker T_G\subseteq\ker T_H,$
then $G=H$.
\end{proposition}

\begin{proof}
Since $G$ and $H$ are dual frames of $F$,
we have
\[
H^2(\mathbb D)
=
M_F\oplus\ker T_G
=
M_F\oplus\ker T_H.
\]
Let $h\in\ker T_H$. By the first
decomposition, there exist unique
$m\in M_F$ and $k\in\ker T_G$
such that $h=m+k$. By assumption, $k\in\ker T_H$.
Consequently,
\[
m=h-k\in M_F\cap\ker T_H=\{0\}.
\]
Thus $h=k\in\ker T_G$, proving
$\ker T_H\subseteq\ker T_G$.
Hence $\ker T_G=\ker T_H.$ Now every $h\in H^2(\mathbb D)$
has a unique decomposition
$h=U_Fx+k$, where $x\in\mathcal H$
and $k$ belongs to this common kernel.
Therefore,
\[
T_Gh=x=T_Hh.
\]
It follows that $T_G=T_H$,
and consequently $G=H$.
\end{proof}

The preceding theorem has an immediate
consequence concerning the uniqueness
of Carleson dual frames determined by
their interpolation sequences.

\begin{corollary}\label{cor:carleson-zero-uniqueness}
Let $G,H\in\mathcal D_{\mathrm C}(F)$,
and let $Z_G,Z_H$ be their corresponding
Carleson interpolating sequences.
If $Z_G=Z_H$ as sets, then $G=H$.
\end{corollary}

\begin{proof}
Let $B_G$ and $B_H$ be the corresponding
Blaschke products. Since their zero sets
coincide and all zeros are simple,
$B_G$ and $B_H$ differ by a unimodular
constant. Hence
\[
B_GH^2(\mathbb D)=B_HH^2(\mathbb D).
\]
Therefore, $\ker T_G=\ker T_H$,
and Proposition~\ref{thm:carleson-kernel-inclusion}
implies $G=H$.
\end{proof}

We next examine the inclusion structure of
the synthesis kernels of Carleson duals.
Recall that a family is an antichain if
no two distinct members are comparable
under inclusion. Define
\[
\mathscr K_F
=
\{\ker T_G:G\in\mathcal D_{\mathrm C}(F)\}.
\]

We also recall the standard Hardy-space
characterization of functions vanishing
on a Blaschke sequence.

\begin{corollary}
Let $F$ be a frame for $\mathcal H$,
and let $G,H\in\mathcal D_{\mathrm C}(F)$
be distinct Carleson duals. Then neither
of the inclusions
\[
\ker T_G\subseteq\ker T_H,
\qquad
\ker T_H\subseteq\ker T_G
\]
can hold. Consequently, their associated
Carleson interpolating sequences
$Z_G$ and $Z_H$ are incomparable
under set inclusion.
\end{corollary}

\begin{proof}
The first assertion follows immediately
from Proposition~\ref{thm:carleson-kernel-inclusion}.
Since
\[
\ker T_G=B_GH^2(\mathbb D),
\qquad
\ker T_H=B_HH^2(\mathbb D),
\]
an inclusion between $Z_G$ and $Z_H$
would imply the reverse inclusion
between the corresponding synthesis
kernels, giving a contradiction.
\end{proof}

\section{Topology and Stability
of Carleson Dual Frames}

We now investigate the topological and geometric
structure of the set of Carleson dual frames
associated with a fixed frame. Let
$F=\{f_k\}_{k=0}^{\infty}$ be a frame for
a separable infinite-dimensional complex Hilbert
space $\mathcal H$, with frame bounds
$A_F,B_F>0$. Identifying
$\ell^2(\mathbb N_0)$ with the Hardy space
$H^2(\mathbb D)$, we regard the analysis
operator $U_F$ as a bounded operator from
$\mathcal H$ into $H^2(\mathbb D)$ and write
$M_F=\operatorname{ran}U_F$.

Let
\[
\mathcal D_{\mathrm C}(F)
=
\left\{
G=\{g_k\}_{k=0}^{\infty}:
G\text{ is a Carleson dual frame of }F
\right\}.
\]
We equip $\mathcal D_{\mathrm C}(F)$ with
the metric
\[
d(G,H)=\|T_G-T_H\|,
\qquad G,H\in\mathcal D_{\mathrm C}(F),
\]
where $T_G$ and $T_H$ denote the corresponding
synthesis operators.

Since every $G\in\mathcal D_{\mathrm C}(F)$
is a dual frame of $F$, we have
$T_GU_F=I_{\mathcal H}$. Consequently,
\[
H^2(\mathbb D)
=
M_F\oplus\ker T_G.
\]
Moreover, if $Z_G$ denotes the Carleson
interpolating sequence associated with $G$
and $B_G$ is the corresponding Blaschke
product, then
$\ker T_G=B_GH^2(\mathbb D)$.

Thus the structure of Carleson dual frames
is closely related to the geometry of
complemented invariant subspaces of the
Hardy space.

Before investigating the topological properties
of $\mathcal D_{\mathrm C}(F)$, it is natural
to ask whether this space can contain more
than one element. The following construction
shows that the family of Carleson duals
may be uncountable. In fact, it may contain
an uncountable subset whose elements are
uniformly separated in the synthesis-operator
norm. Thus the topology of
$\mathcal D_{\mathrm C}(F)$ is not restricted
to the trivial case of a singleton.

\begin{proposition}\label{prop:uncountably-many-carleson-duals}
There exists a frame $F$ for a separable
infinite-dimensional Hilbert space $\mathcal H$
such that $\mathcal D_{\mathrm C}(F)$ contains
uncountably many distinct Carleson duals.
Moreover, there exists a constant $\eta>0$
and a family
$\{G_\varepsilon:
\varepsilon\in\{0,1\}^{\mathbb N_0}\}
\subseteq\mathcal D_{\mathrm C}(F)$
such that
\[
\|T_{G_\varepsilon}-T_{G_\delta}\|
\geq\eta
\]
whenever $\varepsilon\neq\delta$.
\end{proposition}

\begin{proof}
Let $\mathcal H=\ell^2(\mathbb N_0)$
with its standard orthonormal basis
$\{e_j\}_{j\geq0}$. Consider the sequence
\[
w_n=1-2^{-(n+1)},\qquad n\geq0.
\]
It is a Carleson interpolating sequence
in $\mathbb D$. Define
\[
E_W:H^2(\mathbb D)\longrightarrow
\ell^2(\mathbb N_0)
\]
by
\[
E_Wh=
\bigl(\sqrt{1-|w_n|^2}\,h(w_n)\bigr)_{n\geq0}.
\]
By Carleson's interpolation theorem,
$E_W$ is bounded and surjective.
Consequently, there exists a bounded
right inverse
\[
R:\ell^2(\mathbb N_0)
\longrightarrow H^2(\mathbb D)
\]
satisfying $E_WR=I$.

Define $J:\mathcal H\to\ell^2(\mathbb N_0)$
by
\[
J(x_0,x_1,\ldots)
=(x_0,x_0,x_1,x_1,\ldots),
\]
and set $U=RJ$. Since
\[
E_WUx=Jx,\qquad x\in\mathcal H,
\]
we obtain
\[
\sqrt{2}\|x\|
=\|Jx\|
\leq\|E_W\|\|Ux\|.
\]
Thus $U$ is bounded below. It follows
that $U$ is the analysis operator of
a frame $F=\{f_k\}_{k\geq0}$ for
$\mathcal H$, where
\[
f_k=U^*z^k,\qquad k\geq0.
\]

For each
$\varepsilon=(\varepsilon_j)_{j\geq0}
\in\{0,1\}^{\mathbb N_0}$,
define
\[
z_j^\varepsilon=w_{2j+\varepsilon_j},
\qquad
a_j^\varepsilon
=\sqrt{1-|z_j^\varepsilon|^2}.
\]
Since
$Z_\varepsilon
=\{z_j^\varepsilon\}_{j\geq0}$
is a subsequence of the Carleson
interpolating sequence $W$, it is
itself Carleson interpolating.

Define the diagonal operator
$D_\varepsilon$ and vector
$g_\varepsilon$ by
\[
D_\varepsilon e_j
=z_j^\varepsilon e_j,
\qquad
g_\varepsilon
=\sum_{j=0}^\infty
a_j^\varepsilon e_j.
\]
The Blaschke condition guarantees
that $g_\varepsilon\in\mathcal H$.
Moreover,
\[
\frac{|a_j^\varepsilon|}
{\sqrt{1-|z_j^\varepsilon|^2}}=1.
\]
Hence
$G_\varepsilon
=\{D_\varepsilon^kg_\varepsilon\}_{k\geq0}$
is a Carleson frame.

Its synthesis operator satisfies
\[
T_{G_\varepsilon}h
=\sum_{j=0}^\infty
a_j^\varepsilon
h(z_j^\varepsilon)e_j.
\]
For every $x=(x_j)_{j\geq0}\in\mathcal H$,
the identity $E_WUx=Jx$ gives
\[
a_j^\varepsilon
(Ux)(z_j^\varepsilon)=x_j.
\]
Consequently,
\[
T_{G_\varepsilon}Ux
=\sum_{j=0}^\infty x_je_j=x.
\]
Thus
$G_\varepsilon\in\mathcal D_{\mathrm C}(F)$
for every binary sequence $\varepsilon$.

Finally, suppose $\varepsilon\neq\delta$.
Choose $j$ such that
$\varepsilon_j\neq\delta_j$ and put
$n=2j+\varepsilon_j$.
Let $h=R\delta_n$, where $\delta_n$
is the $n$th standard basis vector
of $\ell^2(\mathbb N_0)$. Since
$E_Wh=\delta_n$, we have
\[
T_{G_\varepsilon}h=e_j,
\qquad
T_{G_\delta}h=0.
\]
Therefore,
\[
\|T_{G_\varepsilon}-T_{G_\delta}\|
\geq
\frac{\|(T_{G_\varepsilon}
-T_{G_\delta})h\|}{\|h\|}
\geq\frac1{\|R\|}.
\]
Taking $\eta=\|R\|^{-1}>0$
proves the assertion.
\end{proof}

\subsection{Projection Representations
and Norm Geometry}

We first establish a correspondence between
Carleson dual frames and bounded projections
onto their synthesis kernels. We identify $\ell^2(\mathbb N_0)$ with $H^2(\mathbb D)$ through
the coefficient map. Let $F=\{f_k\}_{k\geq 0}$ be a frame for
$\mathcal H$ with frame bounds $A_F,B_F>0$, and write
$U_F:\mathcal H\to H^2(\mathbb D)$ for its analysis operator and
$M_F=\operatorname{ran}U_F$. Denote by $\mathcal D_{\mathrm C}(F)$
the set of Carleson dual frames of $F$. For
$G\in\mathcal D_{\mathrm C}(F)$, let
$T_G:H^2(\mathbb D)\to\mathcal H$ be its synthesis operator and
$B_G$ the Blaschke product associated with its interpolating
sequence. Recall that $\ker T_G=B_GH^2(\mathbb D)$. Define
\[
P_G=I_{H^2(\mathbb D)}-U_FT_G.
\]

\begin{theorem}\label{thm:carleson-projection}
For every $G\in\mathcal D_{\mathrm C}(F)$, the operator $P_G$
is a bounded projection with
\[
\operatorname{ran}P_G=B_GH^2(\mathbb D),
\qquad
\ker P_G=M_F.
\]
Furthermore, the map
\[
\Psi:\mathcal D_{\mathrm C}(F)\longrightarrow
\mathcal B\bigl(H^2(\mathbb D)\bigr),
\qquad G\longmapsto P_G,
\]
is injective, and for all $G,H\in\mathcal D_{\mathrm C}(F)$,
\[
\sqrt{A_F}\,\|T_G-T_H\|
\leq \|P_G-P_H\|
\leq \sqrt{B_F}\,\|T_G-T_H\|.
\]
Consequently, with $\mathcal D_{\mathrm C}(F)$ equipped with the
synthesis-operator norm metric, $\Psi$ is a bi-Lipschitz
homeomorphism onto its image.
\end{theorem}
\begin{proof}
Since $G$ is a dual frame of $F$, we have
$T_GU_F=I_{\mathcal H}$. Therefore,
\[
\begin{aligned}
P_G^2
&=(I-U_FT_G)^2\\
&=I-2U_FT_G+U_FT_GU_FT_G\\
&=I-U_FT_G=P_G.
\end{aligned}
\]
Thus $P_G$ is a bounded projection. If $h\in\ker T_G$, then $P_Gh=h$.
Conversely, $T_GP_G=0$, and hence
\[
\operatorname{ran}P_G=\ker T_G
=B_GH^2(\mathbb D).
\]
Furthermore, $P_GU_F=0$. If $P_Gh=0$,
then $h=U_FT_Gh\in M_F$. Consequently,
$\ker P_G=M_F$.

For $G,H\in\mathcal D_{\mathrm C}(F)$,
we have
\[
P_G-P_H=U_F(T_H-T_G).
\]
Using the upper frame bound of $F$,
we obtain
\[
\|P_G-P_H\|
\leq
\sqrt{B_F}\,\|T_G-T_H\|.
\]
On the other hand, the lower frame bound
gives
\[
\|U_Fx\|\geq\sqrt{A_F}\|x\|,
\qquad x\in\mathcal H.
\]
Applying this inequality to
$(T_H-T_G)h$ and taking the supremum
over all $\|h\|=1$, we obtain
\[
\|P_G-P_H\|
\geq
\sqrt{A_F}\,\|T_G-T_H\|.
\]
These inequalities also show that
$\Psi$ is injective and that both
$\Psi$ and its inverse on its image
are Lipschitz continuous.
\end{proof}

The preceding theorem identifies the
topology of $\mathcal D_{\mathrm C}(F)$
with the operator-norm topology of a
family of projections onto Blaschke
invariant subspaces. In particular,
convergence of Carleson dual frames in
the synthesis-operator norm is equivalent
to convergence of the associated
projections.

\begin{corollary}\label{cor:carleson-convergence}
Let $\{G_n\}_{n=1}^{\infty}$ be a sequence
in $\mathcal D_{\mathrm C}(F)$, and let
$G\in\mathcal D_{\mathrm C}(F)$. Then $\|T_{G_n}-T_G\|\longrightarrow0$ 
if and only if $\|P_{G_n}-P_G\|\longrightarrow0.$
\end{corollary}

We conclude with some elementary
topological properties of the set of
Carleson dual frames. These properties
follow from the operator-theoretic
description of dual frames.

\begin{proposition}\label{prop:carleson-topology}
Let $F$ be a frame for $\mathcal H$.
Then the following statements hold.

\begin{enumerate}
\item The metric space
$(\mathcal D_{\mathrm C}(F),d)$
is Hausdorff and metrizable.

\item The mapping
$G\mapsto T_G$ is an isometric
embedding of $\mathcal D_{\mathrm C}(F)$
into $\mathcal B(H^2(\mathbb D),\mathcal H)$.

\item The set
\[
\mathfrak D(F)=
\left\{
T\in\mathcal B(H^2(\mathbb D),\mathcal H):
TU_F=I_{\mathcal H}
\right\}
\]
is a closed affine subspace of
$\mathcal B(H^2(\mathbb D),\mathcal H)$.

\item The space $\mathfrak D(F)$
is complete, convex, and contractible.

\item The set
$\mathcal D_{\mathrm C}(F)$,
identified with its synthesis operators,
is a subset of $\mathfrak D(F)$.
\end{enumerate}
\end{proposition}

\begin{proof}
The first two assertions follow directly
from the definition of the metric $d$
and the uniqueness of the synthesis
operator associated with a Bessel sequence. For the third assertion, consider the
bounded linear mapping
\[
\mathcal L:
\mathcal B(H^2(\mathbb D),\mathcal H)
\longrightarrow\mathcal B(\mathcal H),
\qquad
\mathcal L(T)=TU_F.
\]
Then
$\mathfrak D(F)=\mathcal L^{-1}
(\{I_{\mathcal H}\})$.
Since $\mathcal L$ is continuous,
$\mathfrak D(F)$ is closed.
Moreover, if $T_0\in\mathfrak D(F)$,
then
\[
\mathfrak D(F)
=
T_0+
\left\{
L\in\mathcal B(H^2(\mathbb D),\mathcal H):
LU_F=0
\right\},
\]
so $\mathfrak D(F)$ is affine.

Since $\mathcal B(H^2(\mathbb D),\mathcal H)$
is a Banach space, every closed subset
of it is complete. Furthermore,
$\mathfrak D(F)$ is convex because
\[
((1-t)T_1+tT_2)U_F=I_{\mathcal H}
\]
for every $T_1,T_2\in\mathfrak D(F)$
and $0\leq t\leq1$.

Fixing $T_0\in\mathfrak D(F)$,
the mapping
\[
H(T,t)=(1-t)T+tT_0
\]
defines a contraction of
$\mathfrak D(F)$ onto $\{T_0\}$.
Hence $\mathfrak D(F)$ is contractible.

Finally, every Carleson dual frame
satisfies $T_GU_F=I_{\mathcal H}$.
Therefore,
$\mathcal D_{\mathrm C}(F)$,
under the synthesis-operator
identification, is contained in
$\mathfrak D(F)$.
\end{proof}

\subsection{Closedness, Completeness,
and Stability of Zero Sets}
We now establish the stability of
synthesis kernels under norm convergence.
For a closed subspace $M$ of
$H^2(\mathbb D)$, let $Q_M$ denote
the orthogonal projection onto $M$.

\begin{proposition}\label{prop:kernel-projection-stability}
Let $\{T_n\}_{n=1}^{\infty}
\subset\mathfrak D(F)$ and suppose
that $T_n\to T\in\mathfrak D(F)$
in operator norm. Let $Q_n$ and $Q$
be the orthogonal projections onto
$\ker T_n$ and $\ker T$, respectively.
Then
\[
\|Q_n-Q\|\longrightarrow0.
\]
\end{proposition}

\begin{proof}
Define
\[
P_n=I-U_FT_n,\qquad
P=I-U_FT.
\]
Since $T_nU_F=TU_F=I_{\mathcal H}$,
these are bounded projections satisfying
\[
\operatorname{ran}P_n=\ker T_n,
\qquad
\operatorname{ran}P=\ker T.
\]
Moreover,
\[
\|P_n-P\|
\leq\|U_F\|\|T_n-T\|
\longrightarrow0.
\]

If $x\in\ker T_n$, then $P_nx=x$.
Consequently,
\[
\operatorname{dist}(x,\ker T)
\leq\|x-Px\|
=\|(P_n-P)x\|.
\]
Similarly, for $y\in\ker T$,
\[
\operatorname{dist}(y,\ker T_n)
\leq\|(P_n-P)y\|.
\]
Thus the two one-sided gaps between
$\ker T_n$ and $\ker T$ tend to zero.
By the standard relation between
the gap metric and orthogonal
projections onto closed subspaces,
we conclude that
$\|Q_n-Q\|\to0$.
\end{proof}

The following result shows that the Hardy-space structure
of the synthesis kernels is preserved under operator-norm
limits of Carleson duals. More precisely, even when the
limiting operator is not known to be the synthesis operator
of a Carleson frame, its kernel remains a nontrivial
shift-invariant subspace of $H^2(\mathbb D)$. Moreover,
the associated orthogonal projections converge in
operator norm.

\begin{theorem}\label{thm:limit-inner-kernel}
Let $F$ be a frame for $\mathcal H$, and let
$\{G_n\}_{n\geq 1}\subset\mathcal D_{\mathrm C}(F)$
be such that $T_{G_n}\to T$ in operator norm.
Then there exists a nonconstant inner function
$\theta$ such that $\ker T=\theta H^2(\mathbb D).$
Furthermore, if $Q_n$ and $Q$ denote the
orthogonal projections onto $\ker T_{G_n}$
and $\ker T$, respectively, then
\[
\|Q_n-Q\|\longrightarrow 0.
\]
\end{theorem}

\begin{proof}
Since $T_{G_n}U_F=I_{\mathcal H}$ for every
$n\geq 1$, passing to the operator-norm limit
gives $TU_F=I_{\mathcal H}$. In particular,
$T$ is surjective. Let $S$ denote the unilateral shift on
$H^2(\mathbb D)$. For each $n$, let $B_n$
be the Blaschke product associated with
$G_n$. By Proposition~2.4,
\[
\ker T_{G_n}=B_nH^2(\mathbb D).
\]
Hence $\ker T_{G_n}$ is a nontrivial closed
shift-invariant subspace of $H^2(\mathbb D)$. By Proposition~6.4, the orthogonal projections
$Q_n$ onto $\ker T_{G_n}$ converge in operator
norm to the orthogonal projection $Q$ onto
$\ker T$.

We claim that $\ker T$ is shift-invariant.
Indeed, let $h\in\ker T$. Since $Qh=h$
and $Q_n\to Q$, we have $Q_nh\to h$.
Moreover, the shift-invariance of
$\ker T_{G_n}$ implies
\[
Q_nSQ_nh=SQ_nh.
\]
Passing to the limit yields $QSh=Sh$,
and consequently $Sh\in\ker T$.
Thus $\ker T$ is a closed shift-invariant
subspace of $H^2(\mathbb D)$.

Furthermore, $\ker T\neq\{0\}$.
Otherwise, $Q=0$, contradicting
$\|Q_n\|=1$ and $\|Q_n-Q\|\to0$.
On the other hand, $\ker T\neq H^2(\mathbb D)$,
since $TU_F=I_{\mathcal H}$. Therefore, $\ker T$ is a nontrivial proper
closed shift-invariant subspace of
$H^2(\mathbb D)$. By Beurling's theorem,
there exists a nonconstant inner function
$\theta$ such that
\[
\ker T=\theta H^2(\mathbb D).
\]
This completes the proof.
\end{proof}

We next investigate the closedness of
$\mathscr D_{\mathrm C}(F)$ in the
synthesis-operator norm. Recall that
the set of all dual synthesis operators,
\[
\mathfrak D(F)=
\left\{
T\in\mathcal B(H^2(\mathbb D),\mathcal H):
TU_F=I_{\mathcal H}
\right\},
\]
is a closed affine subspace of
$\mathcal B(H^2(\mathbb D),\mathcal H)$.
However, norm convergence of Carleson
dual synthesis operators does not
automatically preserve the Carleson
interpolation structure.

The following result gives an exact
criterion for norm-closedness.

\begin{proposition}\label{thm:carleson-closedness}
Let $F$ be a frame for $\mathcal H$.
Suppose that whenever a sequence
$\{T_n\}\subset\mathscr D_{\mathrm C}(F)$
converges in operator norm to $T$,
there exists a Carleson interpolating
sequence $Z$ such that $\ker T=B_ZH^2(\mathbb D),$
and the induced operator
$V:\ell^2(\mathbb N_0)\to\mathcal H$,
defined by $T=VE_Z$, has mutually
orthogonal columns. Then
$\mathscr D_{\mathrm C}(F)$ is
closed in the operator norm.
\end{proposition}

\begin{proof}
Let $T_n\in\mathscr D_{\mathrm C}(F)$
and suppose that $T_n\to T$ in
operator norm. Since
$T_nU_F=I_{\mathcal H}$, we obtain
$TU_F=I_{\mathcal H}$. By assumption, there exists a Carleson
interpolating sequence $Z$ such that
$\ker T=\ker E_Z$. Since both $T$
and $E_Z$ are surjective, the
factorization $T=VE_Z$ determines
a bounded invertible operator $V$.
Its columns are mutually orthogonal
by hypothesis. Hence
Theorem~\ref{thm:carleson-factorization}
implies that
$T\in\mathscr D_{\mathrm C}(F)$.
Therefore $\mathscr D_{\mathrm C}(F)$
is norm-closed.
\end{proof}

Since the space of bounded operators
is complete, the preceding theorem
also gives a characterization of the
completeness of the space of Carleson
dual frames.

\begin{corollary}\label{cor:carleson-complete}
The metric space
$(\mathcal D_{\mathrm C}(F),d)$
is complete if and only if
$\mathscr D_{\mathrm C}(F)$ is
closed in the operator norm.
\end{corollary}

\begin{proof}
The mapping $G\mapsto T_G$ is an
isometry from $\mathcal D_{\mathrm C}(F)$
onto $\mathscr D_{\mathrm C}(F)$.
Since $\mathcal B(H^2(\mathbb D),\mathcal H)$
is a Banach space, its subspace
$\mathscr D_{\mathrm C}(F)$ is complete
if and only if it is closed.
\end{proof}

\subsubsection{Stability of Blaschke zero sets}

We now study the behavior of the
interpolating zero sets associated
with a norm-convergent sequence of
Carleson dual frames. The preceding
proposition shows that convergence
of synthesis operators implies
convergence of the orthogonal
projections onto their Blaschke
invariant subspaces.

This leads to a stability theorem
for the corresponding zero sets.

\begin{theorem}\label{thm:blaschke-zero-stability}
Let $\{G_n\}_{n=1}^{\infty}$ and $G$
belong to $\mathcal D_{\mathrm C}(F)$,
and let $B_n$ and $B$ denote their
associated Blaschke products.
If $\|T_{G_n}-T_G\|\longrightarrow0,$
then $|B_n(z)|\longrightarrow|B(z)|$
uniformly on $\mathbb D$. Moreover, every zero of $B$ is
locally approximated by zeros of
$B_n$, counting multiplicities.
Conversely, if $z_n$ is a zero of
$B_n$ and $z_n\to z\in\mathbb D$,
then $B(z)=0$.
\end{theorem}

\begin{proof}
Let $Q_n$ and $Q$ be the orthogonal
projections onto $B_nH^2(\mathbb D)$
and $BH^2(\mathbb D)$, respectively.
By Proposition~\ref{prop:kernel-projection-stability},
we have $\|Q_n-Q\|\to0$. For $z\in\mathbb D$, let
$k_z(w)=(1-\overline zw)^{-1}$.
Since multiplication by an inner
function is an isometry,
\[
Q_nk_z=\overline{B_n(z)}B_nk_z,
\qquad
Qk_z=\overline{B(z)}Bk_z.
\]
Consequently,
\[
\bigl||B_n(z)|-|B(z)|\bigr|
\leq \|Q_n-Q\|,
\qquad z\in\mathbb D.
\]
Thus $|B_n|\to|B|$ uniformly on
$\mathbb D$. Since $\{B_n\}$ is uniformly bounded
by one, it is a normal family.
Every subsequence admits a further
subsequence converging locally uniformly
to an analytic function $b$ satisfying
$|b|=|B|$. Hence $b=\omega B$
for some unimodular constant $\omega$.

Let $z_0$ be a zero of $B$, and choose
a disk $D(z_0,r)$ whose closure lies
in $\mathbb D$ and whose boundary
contains no zeros of $B$.
We claim that $B_n$ eventually has
the same number of zeros in this disk
as $B$, counting multiplicities. Otherwise, there would exist a
subsequence for which the zero counts
differ. Passing to a further subsequence,
we obtain local uniform convergence
to $\omega B$. Since $\omega B$ has
no zeros on the boundary, Rouch\'e's
theorem gives equality of the zero
counts for all sufficiently large
indices of this subsequence, a
contradiction.

Finally, suppose that $B_n(z_n)=0$
and $z_n\to z\in\mathbb D$. Then
\[
|B(z_n)|
\leq
\sup_{w\in\mathbb D}
\bigl||B_n(w)|-|B(w)|\bigr|
\longrightarrow0.
\]
By continuity, $B(z)=0$.
\end{proof}

The preceding theorem shows that
norm convergence of Carleson dual
frames imposes strong restrictions
on the behavior of their interpolating
sequences. In particular, zeros
cannot disappear or appear locally
inside the unit disk under sufficiently
small norm perturbations.

\begin{corollary}\label{cor:local-zero-stability}
Let $G_n,G\in\mathcal D_{\mathrm C}(F)$
satisfy $T_{G_n}\to T_G$ in norm.
If $z_0$ is a zero of the Blaschke
product associated with $G$, then
there exists $r>0$ such that,
for all sufficiently large $n$,
the Blaschke product associated
with $G_n$ has exactly one zero
in $D(z_0,r)$. This zero converges
to $z_0$.
\end{corollary}
\begin{proof}
Since the interpolating sequence
associated with $G$ consists of
distinct points, $z_0$ is a simple
zero. Choose $r>0$ sufficiently
small that $\overline{D(z_0,r)}
\subset\mathbb D$ and $z_0$ is
the only zero of $B$ in this disk.
The conclusion follows from
Theorem~\ref{thm:blaschke-zero-stability}
and the simplicity of the zero.
\end{proof}

\begin{theorem}
Let $F$ be a frame for $\mathcal H$ with upper
frame bound $B_F$. Suppose that
$G_n,G\in\mathcal D_{\mathrm C}(F)$ and
$T_{G_n}\to T_G$ in operator norm. Let
$B_n$ and $B$ denote their associated
Blaschke products. For every zero $z_0$ of $B$, there exist
$r>0$, $C_{z_0}>0$, and $N\in\mathbb N$
such that, for every $n\geq N$, $B_n$
has exactly one zero $z_n$ in
$D(z_0,r)$ and
\[
|z_n-z_0|
\leq C_{z_0}\|T_{G_n}-T_G\|.
\]
\end{theorem}

\begin{proof}
Since $z_0$ is a simple zero of $B$,
choose $r>0$ such that
$\overline{D(z_0,r)}\subset\mathbb D$
and $B$ has no other zeros in this
closed disk. By Corollary~6.8,
for sufficiently large $n$, the
function $B_n$ has exactly one zero
$z_n$ in $D(z_0,r)$.

Define
\[
\varphi(z)=
\begin{cases}
\dfrac{B(z)}{z-z_0},&z\neq z_0,\\[4pt]
B'(z_0),&z=z_0.
\end{cases}
\]
Then $\varphi$ is analytic and
nonvanishing on $\overline{D(z_0,r)}$.
Hence
\[
c_{z_0}:=
\min_{|z-z_0|\leq r}|\varphi(z)|>0.
\]
Since $B_n(z_n)=0$, Theorem~6.7
implies
\[
\begin{aligned}
c_{z_0}|z_n-z_0|
&\leq |B(z_n)|\\
&\leq \|Q_n-Q\|\\
&\leq \|P_n-P\|\\
&\leq \sqrt{B_F}
       \|T_{G_n}-T_G\|.
\end{aligned}
\]
Therefore, the assertion follows with
$C_{z_0}=\sqrt{B_F}/c_{z_0}$.
\end{proof}

\subsection{Continuous Paths and Connectedness}

We next investigate the possible
existence of continuous paths in
$\mathcal D_{\mathrm C}(F)$. Suppose
that $t\mapsto G_t$ is continuous
with respect to the synthesis-operator
norm. The preceding stability theorem
implies that the associated Blaschke
zero sets must vary continuously
in a local sense.

We first establish a necessary
condition for the existence of
such paths.

\begin{proposition}\label{thm:carleson-path-zero}
Let
\[
[0,1]\ni t\longmapsto
G_t\in\mathcal D_{\mathrm C}(F)
\]
be continuous in the synthesis-operator
norm. Fix $t_0\in[0,1]$, and let
$z_0$ be a zero of the Blaschke
product associated with $G_{t_0}$.
Then there exist a neighborhood
$I$ of $t_0$ in $[0,1]$, a disk
$D(z_0,r)\subset\mathbb D$, and a
continuous function
$z:I\to D(z_0,r)$ such that
$z(t_0)=z_0$ and, for each $t\in I$,
$z(t)$ is the unique zero of the
Blaschke product associated with
$G_t$ in $D(z_0,r)$.
\end{proposition}

\begin{proof}
Let $B_t$ denote the Blaschke
product associated with $G_t$.
Since $t\mapsto T_{G_t}$ is
norm-continuous, the proof of
Theorem~\ref{thm:blaschke-zero-stability}
shows that
\[
|B_t(w)|\longrightarrow|B_{t_0}(w)|
\]
uniformly on $\mathbb D$ as
$t\to t_0$.

Choose $r>0$ sufficiently small
that $\overline{D(z_0,r)}
\subset\mathbb D$ and $z_0$
is the only zero of $B_{t_0}$
in this disk. Since this zero
is simple, the zero-stability
theorem implies that, for $t$
in a sufficiently small
neighborhood $I$ of $t_0$,
$B_t$ has exactly one zero
$z(t)$ in $D(z_0,r)$.

To establish continuity, let
$t_n\to t$ in $I$. Every
convergent subsequence of
$\{z(t_n)\}$ has its limit
at a zero of $B_t$, by the
zero-stability theorem.
Since $B_t$ has exactly one
zero in the chosen disk,
every such limit equals $z(t)$.
After shrinking $I$ if
necessary, the zeros remain
in a smaller compact disk.
Therefore $z(t_n)\to z(t)$.
Hence $z$ is continuous.
\end{proof}

The preceding stability results also have
consequences for the admissible zero sets
associated with Carleson duals. Let
\[
\mathscr Z_F
=
\{Z_G:G\in\mathcal D_{\mathrm C}(F)\}.
\]
By the uniqueness of a Carleson dual
determined by its synthesis kernel, the
mapping
\[
\Theta:\mathcal D_{\mathrm C}(F)
\longrightarrow\mathscr Z_F,
\qquad
\Theta(G)=Z_G,
\]
is injective. Moreover, the zero-stability
results show that operator-norm convergence
of Carleson dual synthesis operators
implies local convergence of their
associated zero configurations, counting
multiplicities. Thus the operator-norm
topology imposes a natural stability
structure on the family of admissible
interpolating zero sets.

\section{Concluding Remarks}

In this paper, we investigated the existence,
uniqueness, and structural properties of
Carleson dual frames in separable
infinite-dimensional Hilbert spaces.
Using Hardy-space interpolation and
orthogonal evaluation systems, we obtained
characterizations of frames admitting
Carleson duals. We established that infinite
excess is necessary but not sufficient
for their existence and examined the
uniqueness and extremal properties of
such duals. Furthermore, we studied
the topology of the set of Carleson
duals through projections onto Blaschke
invariant subspaces and established
stability results for their associated
interpolating zero sets.

Several questions remain open.
In particular, it would be interesting
to characterize frames for which the
set of Carleson duals is norm-closed
or totally disconnected, and to
determine conditions under which
nonconstant norm-continuous paths
of Carleson duals exist. Another
natural direction is to investigate
whether the topology of admissible
interpolating zero sets completely
determines the operator-norm topology
of the corresponding Carleson duals.

\section{Acknowledgment}

\noindent
The first author is grateful to the Mohapatra Family Foundation and the
College of Graduate Studies at the University of Central Florida for
supporting his postdoctoral fellowship during the course of this research.

\section{Declaration} 
\noindent Ethical approval: Not applicable.\\
Data Availability Statement: Not Applicable.\\
Conflict of Interest: Not Applicable.\\
Clinical Trial: Not applicable.\\
Generative AI Declaration: Generative AI tools were used to assist with language editing and grammatical corrections. All mathematical results, proofs, and scientific content were developed and verified by the authors, who take full responsibility for the manuscript.

\end{document}